\documentclass[11pt]{amsart}
\usepackage{amssymb,mathtools}
\usepackage[margin=30mm]{geometry}
\usepackage{booktabs}
\usepackage{enumitem}
\usepackage{xcolor}
\usepackage[colorlinks=true,linkcolor=blue!60!black,citecolor=green!40!black,urlcolor=magenta!60!black]{hyperref}

\numberwithin{equation}{section}
\newtheorem{theorem}{Theorem}[section]
\newtheorem{lemma}[theorem]{Lemma}
\newtheorem{proposition}[theorem]{Proposition}
\newtheorem{corollary}[theorem]{Corollary}
\newtheorem*{theoremA}{Theorem A}
\newtheorem*{theoremB}{Theorem B}
\theoremstyle{definition}

\theoremstyle{remark}
\newtheorem{remark}[theorem]{Remark}

\newcommand{\Q}{\mathbb{Q}}
\newcommand{\Z}{\mathbb{Z}}
\newcommand{\R}{\mathbb{R}}
\newcommand{\F}{\mathbb{F}}
\newcommand{\cO}{\mathcal{O}}
\newcommand{\Cl}{\operatorname{Cl}}
\newcommand{\Pic}{\operatorname{Pic}}
\newcommand{\Jac}{\operatorname{Jac}}
\newcommand{\Br}{\operatorname{Br}}
\newcommand{\Gal}{\operatorname{Gal}}
\newcommand{\divv}{\operatorname{div}}
\newcommand{\supp}{\operatorname{supp}}
\newcommand{\Sel}{\operatorname{Sel}}
\newcommand{\spe}{\operatorname{sp}}

\title{Real quadratic fields whose tame kernel has order divisible by a given prime}
\author{Iwao Kimura}
\address{Department of Mathematics, University of Toyama,
3190 Gofuku, Toyama 930-8555, Japan}
\email{iwao@sci.u-toyama.ac.jp}

\subjclass[2020]{11R70, 19F27, 11R11, 11G30, 11R29}
\keywords{tame kernel, $K_2$ of rings of integers, real quadratic fields, Birch--Tate formula, Jacobians of curves}
\date{December 27, 2026}

\begin{document}

\begin{abstract}
  For every prime $p$, we show that there are infinitely many real
  quadratic fields $F$ such that $p$ divides the order of the tame
  kernel $K_2(\cO_F)$, where $\cO_{F}$ is the ring of integers of
  $F$.  For $p\ge7$, the fields are $\Q(\sqrt{1+4a^p})$ with $a$ in
  suitable residue classes; the proof uses the $\lambda^2$-torsion,
  $\lambda=1-\zeta_p$, of the Jacobian of the curve $y^2+y=x^p$ and Keune's description of
  $K_2(\cO_F)/p$.  We also count such fields: the number with
  discriminant at most $X$ is $\gg X^{2/(p+1)}/(\log X)^2$ for $p\ge7$
  and $\gg X^{1/2}$ for $p=5$, and for $p=3$ their lower density is at
  least $1/8$ and their upper density at most $9/16$.
\end{abstract}

\maketitle
\bibliographystyle{amsalpha}

\section{Introduction}\label{sec:intro}

Let $F$ be a number field and $\cO_F$ its ring of integers. For a finite set $S$,
we denote its cardinality by $\#S$. The tame
kernel $K_2(\cO_F)$ is a finite abelian group \cite{Garland1971}, and
for totally real $F$ the Birch--Tate formula relates its order to the
special value $\zeta_F(-1)$ of the Dedekind zeta function of $F$ (for
abelian $F$, such as a real quadratic field, the odd part of the formula follows from
the work of Mazur and Wiles \cite{MazurWiles1984} together with Tate's
results \cite{Tate1976}). For a real quadratic field $F=\Q(\sqrt d)$ ($d>1$ squarefree),
this makes $\#K_2(\cO_F)$ an arithmetic analogue of a class number,
and it is natural to ask how often a given prime $p$ divides it.

Jordan, Klagsbrun, Poonen, Skinner and Zaytman \cite{JKPSZ2020}
formulated Cohen--Lenstra-type heuristics for $K_2(\cO_F)$ of
quadratic fields; their conjecture \cite[Conj.~1.1]{JKPSZ2020}
predicts that the proportion of real quadratic fields with
$p\mid\#K_2(\cO_F)$ is $1-\prod_{i\ge1}(1-p^{-i})$ for $p\ge5$, in
particular positive. Earlier, Kimura \cite[p.~17]{Kimura2007RIMSB4} computed, for $11\le p\le23$, the proportion of
real quadratic fields $F$ with $p\nmid w_4(F)\zeta_F(-3)$, where $w_4(F)$ is the normalizing
factor defined in \S\ref{subsec:numerical}, and observed that it is close to
$\prod_{i\ge1}(1-p^{-i})$.

For $p=2$, the answer is trivial (every real quadratic field has an element of order $2$ in its
tame kernel). For $p=3$, Browkin showed that $3\mid\#K_2(\cO_F)$ whenever
$d\equiv6\pmod9$, and that, for $3\nmid d$, the $3$-rank of $K_2(\cO_F)$ equals that of the class
group of $\Q(\sqrt{-3d})$ \cite[Thm.~5.6]{Browkin1992} (see also \cite{Browkin1985}). Numerical
heuristics for tame kernels of quadratic fields are in \cite{Browkin2000}, and Kimura
\cite{Kimura2006Demonstratio} gave families for $p=3$ and $p=5$.
For $p\ge7$ we are not aware of a result showing that $p\mid\#K_2(\cO_F)$
for infinitely many real quadratic fields. Hettling \cite{Hettling1989} and Saegusa \cite{Saegusa1991}
obtained infinitely many totally real abelian fields of higher degree with this property, and
Urbanowicz \cite{Urbanowicz1986} gave criteria for $p\mid\#K_2(\cO_F)$ when $F$ has discriminant
$p$ or $4p$, in terms of Bernoulli and Euler numbers.

Our first result settles the qualitative question.
\begin{theoremA}
For every prime $p$ there are infinitely many real quadratic fields $F$ with $p\mid\#K_2(\cO_F)$.
\end{theoremA}

For $p\ge7$, the fields are explicit: if $q\equiv1\pmod p$ is a prime with $q\ge6p^2$, there is
a residue class $x_0\bmod q$ and a finite set $\mathcal E$ with $\#\mathcal E\le(p-1)^2/2$ such that
$p\mid\#K_2(\cO_F)$ for $F=\Q(\sqrt{1+4a^p})$ whenever $a\ge1$, $a\equiv x_0\pmod q$,
$a\notin\mathcal E$ and $4a\not\equiv-1\pmod p$ (Theorem~\ref{thm:main} and
Corollary~\ref{cor:integers}). For instance, $7\mid\#K_2(\cO_F)$ for $F=\Q(\sqrt{1+4a^7})$ whenever
$a\ge1$, $a\bmod29\in\{3,7,11,14,16,17,21,23,24,25\}$ and $a\not\equiv5\pmod7$
(\S\ref{subsec:explicit}; this uses Proposition~\ref{prop:anyq} with $q=29$ and a computation).

The idea is as follows. The curve $C:y^2+y=x^p$ is a quotient of the Fermat curve of exponent $p$,
and its Jacobian $\Jac(C)$ has complex multiplication by $\Z[\zeta_p]$. A congruence for Jacobi sums
shows that the $\lambda^2$-torsion of $\Jac(C)$, $\lambda=1-\zeta_p$, is rational over $\Q(\zeta_p)$, and
it contains a point $T'$ on which $\Gal(\Q(\zeta_p)/\Q)$ acts through $\omega^{-1}$. Writing
$p\Delta=\divv f$ with $[\Delta]=T'$, a point $Q=(x,(-1+\sqrt{1+4x^p})/2)$ defined over
$F=\Q(\sqrt{1+4x^p})$ produces an element $\gamma_Q\in F(\zeta_p)^\times$ whose class lies in
the $\chi$-component of the $p$-Selmer group of $F(\zeta_p)$, where $\chi=\omega^{-1}\chi_d$,
$\omega$ is the Teichm\"uller character and $\chi_d$ the quadratic character of $F$. If
$\gamma_Q$ is not a $p$-th power, this gives a nonzero element of the $\chi$-component of
$\Cl(F(\zeta_p))[p]$, and by Keune's exact sequence \cite{Keune1989} this forces
$p\mid\#K_2(\cO_F)$. The
latter is detected by reduction modulo a prime $q\equiv1\pmod p$, and the Weil bound for an
unramified cyclic cover of $C\bmod q$ shows that a suitable residue class $x_0\bmod q$ exists.

Our second result counts such fields and answers the question quantitatively.

\begin{theoremB}
  For a prime $p$, let $N_p(X)$ be the number of real quadratic fields $F$ with discriminant
  $d_F\le X$ and $p\mid\#K_2(\cO_F)$.
  \begin{enumerate}
  \item If $p\ge7$, then $N_p(X)\gg_p X^{2/(p+1)}/(\log X)^2$.
  \item $N_5(X)\gg X^{1/2}$.
  \item $\liminf_{X\to\infty}N_3(X)/N(X)\ge1/8$ and $\limsup_{X\to\infty}N_3(X)/N(X)\le9/16$, where
    $N(X)$ is the number of real quadratic fields with $d_F\le X$.
  \end{enumerate}
\end{theoremB}

Part (1) comes from counting the squarefree parts of the values of the binary form $b(b^p+4a^p)$,
via a version of a theorem of Stewart and Top \cite{StewartTop1995} with the arguments restricted
to a cone (Lemma~\ref{lem:cone}). Part (2) combines a reflection theorem of Browkin
\cite{Browkin1992} with Byeon's lower bound \cite{Byeon2006} for real quadratic fields whose class number is divisible by $5$
(Byeon's argument uses a version of the Stewart--Top bound with positive arguments, which we
verify in Lemma~\ref{lem:positiveST}). In part (3), the lower bound comes from the class $d\equiv6\pmod9$, and the upper
bound from the average of the $3$-torsion of class groups in congruence classes of discriminants,
due to Nakagawa and Horie \cite{NakagawaHorie1988}. In \S\ref{sec:remarks} we explain how a
second-moment bound announced by Pagano, or a pointwise bound for $\ell$-torsion announced by
Alp\"oge, would improve part (3) (Remarks~\ref{rem:pagano} and~\ref{rem:alpoge}), and we compare
numerical data for $K_2$ and $K_6$ with the heuristics of \cite{JKPSZ2020}.

\section{Preliminaries on \texorpdfstring{$K_2$}{K2} of quadratic fields}\label{sec:prelim}

\subsection{Finiteness}
For a number field $F$, the localization sequence for the Dedekind domain $\cO_F$
\cite[Thm.~III.6.5]{Weibel2013}, together with $K_2(\F_q)=1$ \cite[Cor.~III.6.1.1]{Weibel2013},
gives an exact sequence
\[
  0\to K_2(\cO_F)\to K_2(F)\xrightarrow{\ \partial\ }\textstyle\bigoplus_{v}k_v^\times,
\]
where $v$ runs over the finite places, $k_v$ is the residue field and $\partial$ is the tame symbol.
The group $K_2(\cO_F)$ is finite. Indeed, by Garland \cite[Thm.~0.1]{Garland1971} the kernel of
$K_2(F)\to\bigoplus_v\mu(F_v)$, $v$ running over all noncomplex places (Moore's norm residue
symbols), is finite; dropping the real places enlarges it by at most a group of order $2^{r_1}$, so
the kernel $W$ of the map to $\bigoplus_{v\ \text{finite}}\mu(F_v)$ is finite. By Moore's
theorem, $K_2(F_v)=U_v\oplus\mu(F_v)$ with $U_v$ divisible \cite[Thm.~III.6.2.4]{Weibel2013}, so the
tame symbol $\partial_v$ factors through $\mu(F_v)$, and $W\subset K_2(\cO_F)$. The quotient
$K_2(\cO_F)/W$ embeds into $\bigoplus_v\ker(\mu(F_v)\to k_v^\times)$, and this kernel has order
$\#\mu(F_v)[\ell_v^\infty]$ ($\ell_v$ the residue characteristic), which is $1$ unless
$\ell_v-1\le[F:\Q]$; so $K_2(\cO_F)/W$ is finite (cf.\ \cite[\S\S2--3]{Tate1971Symbols}). Hence
$p\mid\#K_2(\cO_F)$ if and only if $K_2(\cO_F)/p\ne0$.

\subsection{Keune's exact sequence}
Let $p$ be an odd prime, $F$ a number field with $\zeta_p\notin F$, $E=F(\zeta_p)$ and
$\Gamma=\Gal(E/F)$. Keune \cite[Thm.~(5.4)]{Keune1989} proved that there is an exact sequence
\begin{equation}\label{eq:keune}
0\to\bigl(\mu_p\otimes\Cl(\cO_E[1/p])\bigr)^\Gamma\to K_2(\cO_F)/p\to\bigoplus_{\mathfrak p\in S'}\mu_p\to0,
\end{equation}
where $S'$ is the set of places of $F$ above $p$ which split completely in $E$.

In Lemmas~\ref{lem:keune} and~\ref{lem:selmer}, $p\ge5$ and $F=\Q(\sqrt d)$ is a real quadratic
field with discriminant $d$ prime to $p$, and $E=F(\zeta_p)$. Then $F\not\subset\Q(\zeta_p)$, so
$G=\Gal(E/\Q)$ has order $2(p-1)$, prime to $p$. Every $\Z_p[G]$-module $M$ is
the direct sum of its eigenspaces $M^\varphi=\{m: gm=\varphi(g)m\ \forall g\in G\}$, where $\varphi$
runs over the characters $G\to\Z_p^\times$, and $M\mapsto M^\varphi$ is exact. We use this for
$\Cl(E)\otimes\Z_p$, $\Cl(E)[p]$, $\Cl(E)/p$, $\cO_E^\times/p$ and $E^\times/E^{\times p}$. Let
$\omega$ be the Teichm\"uller character ($\sigma\zeta_p=\zeta_p^{\omega(\sigma)}$), $\chi_d$ the
quadratic character of $F$, and
\[
  \chi=\omega^{-1}\chi_d .
\]
The character $\chi$ is odd: $\chi(c)=-1$ for complex conjugation $c$.

\begin{lemma}\label{lem:keune}
Let $p\ge5$ and $p\nmid d$. Then, $p\mid\#K_2(\cO_F)$ if and only if $(\Cl(E)\otimes\Z_p)^\chi\ne0$.
\end{lemma}

\begin{proof}
Since $p\nmid d$, the extension $E/F$ is totally ramified of degree $p-1>1$ above $p$, so
$S'=\emptyset$ in \eqref{eq:keune}. Put $A=\Cl(\cO_E[1/p])\otimes\Z_p$. As $\Gamma$ acts on
$\mu_p$ through $\omega|_\Gamma$, the group $(\mu_p\otimes A)^\Gamma$ is $\mu_p\otimes$ the sum of
the components $(A/p)^\varphi$ with $\omega\varphi|_\Gamma=1$, that is, $\varphi\in\{\omega^{-1},\chi\}$.

The character $\omega^{-1}$ is trivial on $\Gal(E/\Q(\zeta_p))$, which has order $2$, prime to
$p$; since the composite of extension and norm of ideals is multiplication by $2$ on $p$-parts,
extension and norm identify $A^{\omega^{-1}}$ with
$(\Cl(\Z[\zeta_p,1/p])\otimes\Z_p)^{\omega^{-1}}$. Applying \eqref{eq:keune} to $\Q$ shows that
$\mu_p\otimes(\Cl(\Z[\zeta_p,1/p])/p)^{\omega^{-1}}$ injects into $K_2(\Z)/p=0$ (as $K_2(\Z)\cong\Z/2$
\cite[Ex.~III.5.2.2]{Weibel2013}). Hence $A^{\omega^{-1}}=0$, and $K_2(\cO_F)/p\cong\mu_p\otimes(A/p)^\chi$.

Finally $(\Cl(E)\otimes\Z_p)^\chi=A^\chi$: the kernel of $\Cl(E)\otimes\Z_p\to A$ is generated by
the classes of the primes above $p$, so it is a quotient of $\Z_p[G/G_{\mathfrak P}]$ for a prime
$\mathfrak P\mid p$. Since $p$ is totally ramified in $\Q(\zeta_p)$, the decomposition group
$G_{\mathfrak P}$ contains $\Gamma=\Gal(E/F)$, on which $\chi=\omega^{-1}\ne1$; so the
$\chi$-component of this kernel vanishes. As $K_2(\cO_F)$ is finite, the lemma follows.
\end{proof}

\begin{lemma}\label{lem:selmer}
Let $p\ge5$, $p\nmid d$, and let $\gamma\in E^\times$ satisfy:
\begin{enumerate}
\item $v_{\mathfrak P}(\gamma)\equiv0\pmod p$ for every prime $\mathfrak P$ of $E$;
\item $h(\gamma)\equiv\gamma^{\chi(h)}\pmod{E^{\times p}}$ for every $h\in G$, where $\chi(h)\in\Z$
 is any integer representing $\chi(h)\bmod p$;
\item $\gamma\notin E^{\times p}$.
\end{enumerate}
Then, $p\mid\#K_2(\cO_F)$.
\end{lemma}

\begin{proof}
Let $\Sel=\{x\in E^\times/E^{\times p}:(x)=\mathfrak a^p\text{ for a fractional ideal }\mathfrak a\}$.
The sequence
\begin{equation*}
 0\to\cO_E^\times/p\to\Sel\to\Cl(E)[p]\to0, \quad x\mapsto[\mathfrak a],
\end{equation*}
is exact and $G$-equivariant, so it stays exact on $\chi$-components. By (1)--(3), $\gamma$ gives a nonzero
element of $\Sel^\chi$. The minus part of $\cO_E^\times/p$ (on which complex conjugation acts by $-1$) is $\mu_p$, on which $G$ acts by $\omega$
(Dirichlet's unit theorem in its equivariant form: $(\cO_E^\times/\mu_E)\otimes\Q_p$ is the sum of
the even nontrivial characters); since $\chi$ is odd and $\chi\ne\omega$ (as $\chi_d|_\Gamma=1\ne\omega^2|_\Gamma$ for $p\ge5$), $(\cO_E^\times/p)^\chi=0$. Hence $\Cl(E)[p]^\chi\ne0$, so
$(\Cl(E)\otimes\Z_p)^\chi\ne0$ and Lemma~\ref{lem:keune} applies.
\end{proof}

\subsection{The prime \texorpdfstring{$3$}{3}}

\begin{lemma}[cf.\ {\cite[Thm.~5.6]{Browkin1992}}]\label{lem:three}
Let $d>1$ be a squarefree integer and $F=\Q(\sqrt d)$.
\begin{enumerate}
\item If $3\nmid d$, then $\dim_{\F_3}K_2(\cO_F)/3=\dim_{\F_3}\Cl(K)/3$ for $K=\Q(\sqrt{-3d})$.
\item If $d\equiv3\pmod9$, then $\dim_{\F_3}K_2(\cO_F)/3=\dim_{\F_3}\Cl(K')/3$ for $K'=\Q(\sqrt{-d/3})$.
\item If $d\equiv6\pmod9$, then $3\mid\#K_2(\cO_F)$.
\end{enumerate}
\end{lemma}

Parts (1) and (2) are \cite[Thm.~5.6(i)]{Browkin1992}, and part (3) follows from
\cite[Thm.~5.6(ii)]{Browkin1992} (see also \cite{Browkin1985}). We include the short proofs of (1) and (3) from Keune's sequence
\eqref{eq:keune}.

\begin{proof}
Let $E=F(\zeta_3)=\Q(\sqrt d,\sqrt{-3})$ and $\Gamma=\Gal(E/F)=\langle s\rangle$. The group
$G=\Gal(E/\Q)\cong(\Z/2)^2$ has the characters $1$, $\omega$ (the character of $\Q(\sqrt{-3})$),
$\chi_d$ and $\omega\chi_d$ (the character of $\Q(\sqrt{-3d})$).

(1) As $3\nmid d$, the prime $3$ is unramified in $F$ and ramified in $\Q(\sqrt{-3})$, so the places
of $F$ above $3$ ramify in $E$ and $S'=\emptyset$. Let $A=\Cl(\cO_E[1/3])\otimes\Z_3$. Since
$\omega(s)=-1$ and $\chi_d(s)=1$, the group $(\mu_3\otimes A)^\Gamma$ is $\mu_3\otimes$
the sum of $(A/3)^\varphi$ for $\varphi\in\{\omega,\omega\chi_d\}$. The component $A^\omega$ lies
in the part fixed by $\Gal(E/\Q(\sqrt{-3}))$, which is $\Cl(\Z[\zeta_3,1/3])\otimes\Z_3=0$. The
component $A^{\omega\chi_d}$ is the part coming from $K=\Q(\sqrt{-3d})$, namely
$\Cl(\cO_K[1/3])\otimes\Z_3$ (the trivial component is $\Cl(\Z[1/3])\otimes\Z_3=0$). The
discriminant of $K$ is $-3d$ or $-12d$, so $3$ is ramified in $K$, $(3)=\mathfrak p_3^2$. As $[\mathfrak p_3]$ has order at most $2$,
$\Cl(\cO_K[1/3])\otimes\Z_3=\Cl(K)\otimes\Z_3$. So $K_2(\cO_F)/3\cong\mu_3\otimes\Cl(K)/3$.

(3) Write $d=3m$ with $m\equiv2\pmod3$. The prime $3$ ramifies in $F$, and the place $\mathfrak p$
above it has residue field $\F_3$. Since $\sqrt{-3}\sqrt{3m}=3\sqrt{-m}$, we have
$E=F(\sqrt{-m})$, and $-m\equiv1\pmod 3$ is a square in $\F_3$; as $\mathfrak p\nmid2$, $\mathfrak p$
splits in $E$. Thus $S'\ne\emptyset$, and the surjection in \eqref{eq:keune} shows $K_2(\cO_F)/3\ne0$.
\end{proof}

\section{The curve \texorpdfstring{$y^2+y=x^p$}{y2+y=xp}}\label{sec:curve}

\subsection{Notation}\label{subsec:notation}
Throughout this section and the next two (except in the proof of Theorem~A), $p\ge7$ is a prime, $g=(p-1)/2$, $K=\Q(\zeta_p)$,
$\cO=\Z[\zeta_p]$, $\lambda=1-\zeta_p$, and $\sigma_a\in\Gal(K/\Q)$ is $\zeta_p\mapsto\zeta_p^a$.
For an integer $a$ prime to $p$, we write $a^{-1}$ for an integer inverse to $a$ modulo $p$.
Let $C$ be the smooth projective curve over $\Q$ with affine model $y^2+y=x^p$, $\Jac(C)$ its Jacobian,
$[\zeta]$ the automorphism $(x,y)\mapsto(\zeta_px,y)$ of $C_K$, $\iota$ the hyperelliptic involution
$(x,y)\mapsto(x,-1-y)$, $\infty$ the unique point at infinity, and $P_0=[(0,0)-\infty]\in \Jac(C)(\Q)$.
(The substitution $(s,t)=(-y,-x)$ identifies $C$ with the quotient $t^p=s(1-s)$ of the Fermat curve
of exponent $p$.)

\begin{lemma}\label{lem:model}
Let $R=\Z[1/p]$, and let $\mathcal C$ be the scheme obtained by gluing the affine schemes
$U_1=\operatorname{Spec}R[x,y]/(y^2+y-x^p)$ and $U_2=\operatorname{Spec}R[u,w]/(w^2+wu^{g+1}-u)$ along $u=1/x$, $w=y/x^{g+1}$.
Then, $\mathcal C$ is smooth and proper over $R$, every geometric fiber is an integral smooth projective
curve of genus $g$, and $\infty:=\{u=w=0\}$ is a section of $\mathcal C\to\operatorname{Spec}R$
which is, in every fiber, the only point outside $U_1$. The automorphisms $[\zeta]$ and $\iota$
extend to automorphisms of $\mathcal C\otimes\cO[1/p]$.
\end{lemma}

\begin{proof}
Substituting $y=wx^{g+1}$ into $y^2+y=x^p=x^{2g+1}$ and multiplying by $u^{2g+2}$ gives
$w^2+wu^{g+1}=u$, so the gluing is well defined. At a point of $U_1$ over a residue field of
characteristic $\ell\ne p$, the partial derivatives $2y+1$ and $-px^{p-1}$ cannot both vanish: if
$x=0$ then $y^2+y=0$ and $2y+1=\pm1$ (also when $\ell=2$). So $U_1$ is smooth over $R$. A point of
$U_2$ with $u\ne0$ lies in $U_1$; if $u=0$ then $w^2=0$, so $w=0$, and there
$\partial_u(w^2+wu^{g+1}-u)=-1$. Hence $U_2$ is smooth and, in each fiber, $(u,w)=(0,0)$ is the
only point outside $U_1$. The rings $R[x,y]/(y^2+y-x^p)$ and $R[u,w]/(w^2+wu^{g+1}-u)$ are free of
rank $2$ over $R[x]$ and $R[u]$, compatibly with the gluing of $\mathbb P^1_R$, so
$\mathcal C\to\mathbb P^1_R$ is finite and $\mathcal C$ is proper over $R$.

Let $k$ be an algebraically closed field of characteristic $\ne p$. The polynomial $y^2+y-x^p$ is
irreducible in $k[x,y]$: if $\operatorname{char}k\ne2$, its discriminant $1+4x^p$ has odd degree;
if $\operatorname{char}k=2$, a solution $h\in k(x)$ of $h^2+h=x^p$ would lie in $k[x]$ and satisfy
$2\deg h=p$. So $U_1\otimes k$ is integral; the fiber is smooth of relative dimension one, so it has
no isolated points, and the remaining point lies in the closure of $U_1\otimes k$; hence the fiber
is integral. Over $\Q$, the map $x\colon C\to\mathbb P^1$ has degree $2$ and is ramified exactly at the
$p$ roots of $1+4x^p$ and at $\infty$, with $e=2$, so Riemann--Hurwitz
\cite[Tag~0C1F]{Stacks} gives $2g_C-2=-4+(p+1)$, i.e.\ $g_C=g$. The Jacobian of $\mathcal C/R$ is
an abelian scheme over the connected base $\operatorname{Spec}R$ whose fibers are the Jacobians of
the fibers \cite[Thm.~III.8.1 and the text after it]{MilneAV2008}, so all fibers have genus $g$.
Finally $[\zeta]$ is $x\mapsto\zeta_px$ on $U_1$ and $(u,w)\mapsto(\zeta_p^{-1}u,\zeta_p^{-(g+1)}w)$
on $U_2$ (note $\zeta_p^{-(2g+2)}=\zeta_p^{-1}$), and $\iota$ is $y\mapsto-1-y$ on $U_1$ and
$w\mapsto-u^{g+1}-w$ on $U_2$.
\end{proof}

\subsection{Jacobi sums and Frobenius}

\begin{lemma}\label{lem:jacobi}
Let $\F_q$ be a finite field with $q\equiv1\pmod p$, $\psi\colon \F_q^\times\to\mu_p(K)$ a character of
order $p$, extended by $\psi(0)=0$, and $J(\psi,\psi)=\sum_{u\in\F_q}\psi(u)\psi(1-u)\in\cO$. Then,
$J(\psi,\psi)\equiv-1\pmod{\lambda^2}$.
\end{lemma}

\begin{proof}
Write $\psi(u)=\zeta_p^{e(u)}$ with a surjective homomorphism $e\colon \F_q^\times\to\Z/p$, represented
in $\{0,\dots,p-1\}$. Since $\zeta_p=1-\lambda$, $\zeta_p^e\equiv1-e\lambda\pmod{\lambda^2}$, so
\[
  J(\psi,\psi)\equiv\sum_{u\ne0,1}\bigl(1-(e(u)+e(1-u))\lambda\bigr)=(q-2)-2\lambda\sum_{u\ne0,1}e(u)\pmod{\lambda^2}.
\]
Each fiber of $e$ has $(q-1)/p$ elements, so $\sum_{u\ne0}e(u)=(q-1)(p-1)/2\equiv0\pmod p$, and
$e(1)=0$. As $p\cO=\lambda^{p-1}\cO\subset\lambda^2\cO$ and $q-2\equiv-1\pmod p$, the claim follows.
\end{proof}

\begin{lemma}\label{lem:frob}
Let $\mathfrak l\nmid p$ be a prime of $K$ with residue field $\F_q$ (so $q\equiv1\bmod p$),
$\tilde C=\mathcal C\otimes\F_q$, and $\psi$ as in Lemma~\ref{lem:jacobi}. The roots, with
multiplicity, of the characteristic polynomial $P(t)\in\Z[t]$ of the Frobenius endomorphism of
$\Jac(\tilde C)$ are $-J(\psi^i,\psi^i)$, $i=1,\dots,p-1$.
\end{lemma}

\begin{proof}
For $r\ge1$, $(x,y)\mapsto(s,t)=(-y,-x)$ is a bijection between the affine solutions over
$\F_{q^r}$ of $y^2+y=x^p$ and of $t^p=s(1-s)$. With $\psi_r=\psi\circ N_{\F_{q^r}/\F_q}$ (of order
$p$) we have $\#\{t:t^p=w\}=\sum_{i=0}^{p-1}\psi_r^i(w)$ (with $\psi_r^0(0)=1$), so, counting the
point $\infty$ (Lemma~\ref{lem:model}),
\[
  \#\tilde C(\F_{q^r})=1+q^r+\sum_{i=1}^{p-1}J(\psi_r^i,\psi_r^i).
\]
By the Hasse--Davenport relation \cite[Ch.~11, \S4, Thm.~1]{IrelandRosen1990},
$-\mathcal G(\eta\circ N_{\F_{q^r}/\F_q})=(-\mathcal G(\eta))^r$ for the Gauss sums
$\mathcal G(\eta)=\sum_{u\in\F_q}\eta(u)\psi_0(u)$ of the multiplicative characters $\eta$ of $\F_q$,
where $\psi_0$ is a fixed nontrivial additive character of $\F_q$ and the additive character of
$\F_{q^r}$ is $\psi_0$ composed with the trace, and
$J(\eta,\eta)=\mathcal G(\eta)^2/\mathcal G(\eta^2)$ for $\eta^2\ne1$ \cite[Ch.~8, \S3, Thm.~1(d)]{IrelandRosen1990}, which is stated there over $\F_p$ and holds over $\F_q$ with the same proof \cite[Ch.~10, \S3, p.~147]{IrelandRosen1990}. Hence
$J(\psi_r^i,\psi_r^i)=-(-J(\psi^i,\psi^i))^r$ and $\#\tilde C(\F_{q^r})=q^r+1-\sum_i\beta_i^r$ with
$\beta_i=-J(\psi^i,\psi^i)$. On the other hand
$\#\tilde C(\F_{q^r})=q^r+1-\sum_j\alpha_j^r$, where $\alpha_j$ are the roots of $P$
\cite[Thm.~III.11.1]{MilneAV2008}. Since the power sums agree for all $r\ge1$, Newton's identities
give $\{\alpha_j\}=\{\beta_i\}$ as multisets.
\end{proof}

\subsection{A \texorpdfstring{$\lambda^2$}{lambda2}-torsion point}

\begin{proposition}\label{prop:torsion}
The ring $\cO$ acts on $\Jac(C)_K$ via $\zeta_p\mapsto[\zeta]$, and $\Jac(C)[\lambda^2]\subset \Jac(C)(K)$,
$\Jac(C)[\lambda^2]\cong\cO/\lambda^2$, $\Jac(C)[\lambda]=\langle P_0\rangle$. There is $T'\in \Jac(C)(K)$ with
$\lambda T'=P_0$ and $\sigma_aT'=a^{-1}T'$ for all $a$ prime to $p$.
\end{proposition}

\begin{proof}
\emph{Step 1.} The quotient $\phi\colon C_K\to C_K/\langle[\zeta]\rangle$ has function field $K(x^p,y)=K(y)$,
  of genus $0$.
  For a divisor $D$ of degree $0$, $\sum_k[\zeta]^k_*D=\phi^*\phi_*D$ is principal, so
  $\Phi_p([\zeta])=0$ in $\operatorname{End}_K(\Jac(C))$, where $\Phi_p$ is the $p$-th cyclotomic polynomial, and $\cO=\Z[t]/(\Phi_p)\to\operatorname{End}_K(\Jac(C))$ is
  defined. It is injective, since every nonzero ideal of $\cO$ contains a nonzero integer and
  $\operatorname{End}(\Jac(C))$ is torsion free.

\emph{Step 2.} The Tate module $T_p\Jac(C)$ is free of rank $2g=p-1$ over $\Z_p$ \cite[Prop.~I.10.5]{MilneAV2008} and
  a module over the discrete valuation ring $\cO_p=\Z_p[\zeta_p]$ with uniformizer $\lambda$. It is
  torsion free over $\cO_p$, hence free, of rank $1$. So $\Jac(C)[\lambda^k]\cong\cO/\lambda^k$.

\emph{Step 3.} $[\zeta]$ fixes $(0,0)$ and $\infty$, so $\lambda P_0=0$, and $P_0\ne0$ as $g\ge1$. Hence
  $\Jac(C)[\lambda]=\langle P_0\rangle$.

\emph{Step 4.} The absolute Galois group $G_K$ commutes with $[\zeta]$, so it acts on $T_p\Jac(C)\cong\cO_p$ through a
  character $\rho:G_K\to\cO_p^\times$.

\emph{Step 5.} Let $\mathfrak l\nmid p$. By Lemma~\ref{lem:model}, $\Jac(C)$ has good reduction at $\mathfrak l$ with
  reduction $\Jac(\tilde C)$ \cite[Thm.~III.8.1]{MilneAV2008}. By
  \cite[Thm.~IV.3.5 and the discussion after Cor.~IV.3.6]{MilneAV2008}, $V_p\Jac(C)=T_p\Jac(C)\otimes\Q_p$ is unramified at $\mathfrak l$
  and a Frobenius element $\mathrm{Frob}_w$ at a place $w$ of $\bar\Q$ above $\mathfrak l$ has characteristic polynomial $P(t)$
  on $V_p\Jac(C)$. By Cayley--Hamilton, $\beta=\rho(\mathrm{Frob}_w)$ satisfies $P(\beta)=0$, so by
  Lemma~\ref{lem:frob} $\beta=-J(\psi^i,\psi^i)$ for some $i$, and $\beta\equiv1\pmod{\lambda^2}$ by
  Lemma~\ref{lem:jacobi}.

\emph{Step 6.} The field $L=K(\Jac(C)[\lambda^2])$ is a finite Galois extension of $K$ unramified outside $p$. By
  Chebotarev's density theorem \cite[Thm.~8.31]{MilneANT2020}, every element of $\Gal(L/K)$ is a
  Frobenius element at some prime not above $p$; by Step 5 it acts trivially on
  $\Jac(C)[\lambda^2]\cong\cO_p/\lambda^2$. As the action is faithful, $L=K$.

\emph{Step 7.} The elements of $\Gal(K/\Q)$ satisfy $\sigma_a[\zeta]\sigma_a^{-1}=[\zeta]^a$. For
  $x\in \Jac(C)[\lambda^2]$, $\sigma_a(\lambda x)=(1-[\zeta]^a)\sigma_ax=a\lambda\,\sigma_ax$, since
  $1-[\zeta]^a=\lambda(1+[\zeta]+\dots+[\zeta]^{a-1})$ with the second factor $\equiv a\bmod\lambda$,
  and $\lambda^2\sigma_ax=0$ (indeed $(1-[\zeta]^a)^2\sigma_ax=\sigma_a(\lambda^2x)=0$ and
  $1-[\zeta]^a$ is $\lambda$ times a unit of $\cO$; this also shows that $\sigma_a$ preserves
  $\Jac(C)[\lambda^2]$). As $\lambda x\in\langle P_0\rangle$ is rational over $\Q$, we get
  $\lambda(\sigma_ax-a^{-1}x)=0$, i.e.\ $\sigma_ax\equiv a^{-1}x\pmod{\Jac(C)[\lambda]}$. Since
  $\#\Gal(K/\Q)=p-1$ is prime to $p$, Maschke's theorem gives a Galois-stable complement $W'$ of
  $\Jac(C)[\lambda]$ in $\Jac(C)[\lambda^2]$, on which $\sigma_a$ acts as multiplication by $a^{-1}$. A nonzero
  $T\in W'$ is not in $\Jac(C)[\lambda]$, so $\lambda T=jP_0$ with $p\nmid j$; put $T'=j^{-1}T$.

\end{proof}

\begin{lemma}\label{lem:divisor}
There is a divisor $\Delta$ of degree $0$ on $C_K$ with class $T'$ and $f\in K(C)^\times$ with
$\divv f=p\Delta$. For all $a$ prime to $p$, $[\sigma_a\Delta]=a^{-1}T'$ and
$[\iota^*\sigma_a\Delta]=-a^{-1}T'$.
\end{lemma}

\begin{proof}
As $\infty\in C(K)$, $\Jac(C)(K)=\Pic^0(C_K)$ \cite[Thm.~III.1.2]{MilneAV2008}, so $\Delta$ exists, and
$p\Delta$ is principal because $pT'=0$. The identification is compatible with the Galois action.
Since $\iota$ is the hyperelliptic involution, $P+\iota P\sim2\infty$, so $\iota^*$ acts as $-1$ on
$\Pic^0$.
\end{proof}

\section{A criterion from rational points}\label{sec:criterion}

We keep the notation of \S\ref{subsec:notation} and fix $T'$, $\Delta$, $f$ as in
Proposition~\ref{prop:torsion} and Lemma~\ref{lem:divisor}.

\begin{lemma}\label{lem:effective}
The divisor $\Delta$ may be chosen of the form $\Delta=D_0-g\infty$ with $D_0$ an effective divisor
of degree $g$ on $C_K$.
\end{lemma}

\begin{proof}
Let $\Delta_0$ be any choice and $\mathcal L=\cO_{C_K}(\Delta_0+g\infty)$, of degree $g$. By
Riemann--Roch in the form $\deg\mathcal L=e(\mathcal L)-e(\cO_{C_K})$, where $e$ denotes the Euler
characteristic \cite[Tags~0AYR, 0AYY]{Stacks}, $\dim H^0(\mathcal L)\ge e(\mathcal L)=g+1-g=1$. Take $0\ne h\in H^0(\mathcal L)$, put
$D_0=\divv h+\Delta_0+g\infty\ge0$, and replace $f$ by $fh^p$.
\end{proof}

From now on $\Delta=D_0-g\infty$ as in Lemma~\ref{lem:effective}.

\subsection{The criterion}
Let $F=\Q(\sqrt d)$ be a real quadratic field with $p\nmid d$ and $E=F(\zeta_p)$. Then $F\cap K=\Q$
and $\Gal(E/\Q)=\Gal(E/F)\times\Gal(E/K)$; we extend $\sigma_a$ to $E$ by $\sigma_a(\sqrt d)=\sqrt d$
and let $\tau$ be the nontrivial element of $\Gal(E/K)$. For $Q\in C(F)$ we put
\[
  \gamma_Q=\prod_{a=1}^{p-1}\Bigl(\frac{f^{\sigma_a}(Q)}{f^{\sigma_a}(\iota Q)}\Bigr)^{a}\in E^\times,
\]
whenever the values are defined and nonzero; here $f^{\sigma_a}$ is obtained from $f$ by applying
$\sigma_a$ to its coefficients, so that $\divv f^{\sigma_a}=p\,\sigma_a\Delta$.

\begin{proposition}\label{prop:criterion}
Let $Q\in C(F)$ with $\tau Q=\iota Q$, and assume that neither $Q$ nor $\iota Q$ lies in the
support of $\sigma_b\Delta$ for any $b$. If $\gamma_Q\notin E^{\times p}$, then $p\mid\#K_2(\cO_F)$.
\end{proposition}

\begin{proof}
We verify the hypotheses of Lemma~\ref{lem:selmer}. Write $G=\Gal(E/\Q)=\{\sigma_b\tau^\epsilon\}$;
then $\chi(\sigma_b\tau^\epsilon)=(-1)^\epsilon b^{-1}\bmod p$.

\emph{Equivariance.} For $h=\sigma_b\tau^\epsilon$ and $Q'\in C(E)$,
$h(f^{\sigma_a}(Q'))=f^{\sigma_{ab}}(hQ')$, and $hQ=\iota^\epsilon Q$. Substituting $c=ab$,
\[
  h(\gamma_Q)=\prod_c\Bigl(\frac{f^{\sigma_c}(Q)}{f^{\sigma_c}(\iota Q)}\Bigr)^{(-1)^\epsilon cb^{-1}}\equiv\gamma_Q^{\chi(h)}\pmod{E^{\times p}}.
\]

\emph{Valuations at $\mathfrak P\nmid p$.} Let $O=\cO_{E,\mathfrak P}$ with uniformizer $\pi$ and
$\mathcal C_O=\mathcal C\otimes_RO$ (Lemma~\ref{lem:model}). Since $\mathcal C_O$ is smooth over the
regular ring $O$, it is regular \cite[Tag~07NF]{Stacks}; its local rings are factorial
\cite[Tag~0AG0]{Stacks}, so Weil divisors are Cartier \cite[Tag~0BE9]{Stacks}; and its special fiber
$\mathcal C_s=V(\pi)$ is integral (Lemma~\ref{lem:model}). The divisor of $f^{\sigma_a}$ on
$\mathcal C_O$ is $p\overline{\sigma_a\Delta}+m\,\mathcal C_s$ for some $m\in\Z$, where the bar is the
closure. At a closed point $z$ of $\mathcal C_s$ we can write $f^{\sigma_a}=\eta\pi^m\varphi_z^p$ with
$\eta$ a unit and $\varphi_z=\varphi^+/\varphi^-$ a local equation of $\overline{\sigma_a\Delta}$,
with $\varphi^\pm$ prime to $\pi$. By properness $Q$ extends to a section $\bar Q$, and
$\bar Q^*\varphi^\pm\ne0$ since $Q\notin\supp\sigma_a\Delta$. Hence
$v_{\mathfrak P}(f^{\sigma_a}(Q))\equiv m\pmod p$, and likewise for $\iota Q$, so every factor of $\gamma_Q$ has
valuation divisible by $p$ at $\mathfrak P$.

\emph{Valuations at $\mathfrak P\mid p$.} The extension $E/F$ is totally ramified above $p$, so
$\sigma_a\mathfrak P=\mathfrak P$ and $v_{\mathfrak P}(f^{\sigma_a}(Q'))=v_{\mathfrak P}(f(Q'))$ for
$Q'\in\{Q,\iota Q\}$. Thus
$v_{\mathfrak P}(\gamma_Q)=\bigl(v_{\mathfrak P}f(Q)-v_{\mathfrak P}f(\iota Q)\bigr)\cdot p(p-1)/2\equiv0\pmod p$.

Lemma~\ref{lem:selmer} now gives $p\mid\#K_2(\cO_F)$.
\end{proof}

\subsection{Reduction modulo a split prime}
Let $q\equiv1\pmod p$ be a prime and $\mathfrak q_0$ a prime of $K$ above $q$; it has degree one.
Let $O=\cO_{K,\mathfrak q_0}$ with uniformizer $\pi$, and $\tilde C=\mathcal C\otimes\F_q$. Taking
closures in $\mathcal C_O$ and intersecting scheme-theoretically with the special fiber (with
multiplicities given by lengths) defines a homomorphism
$\spe\colon \operatorname{Div}(C_K)\to\operatorname{Div}(\tilde C)$.

\begin{lemma}\label{lem:specialization}
The map $\spe$ preserves degrees, maps principal divisors to principal divisors, and commutes with
$[\zeta]$ and $\iota$; for $h\in K(C)^\times$ normalized as $\pi^{-m}h$ so that its divisor on
$\mathcal C_O$ is horizontal, $\spe(\divv h)=\divv\tilde h$ with $\tilde h$ the restriction to
$\tilde C$. Moreover $\spe(T')\ne0$ in $\Pic^0(\tilde C_{\bar\F_q})$.
\end{lemma}

\begin{proof}
As in the proof of Proposition~\ref{prop:criterion}, $\mathcal C_O$ is regular and Weil divisors are
Cartier. After the normalization the divisor of $h$ on $\mathcal C_O$ is horizontal, and its
restriction to the special fiber is $\divv\tilde h$. The automorphisms $[\zeta]$ and $\iota$ of
$\mathcal C_O$ commute with closure and restriction. The closure of a closed point of degree $e$ is
proper and quasi-finite, hence finite, and torsion free, hence flat, of rank $e$ over $O$; so degrees
are preserved. Hence $\spe$ induces
$\Pic^0(C_K)\to\Pic^0(\tilde C)$, and with $\tilde\lambda=1-[\zeta]$ on $\tilde C$ we get
$\tilde\lambda\,\spe(T')=\spe(P_0)=[(0,0)-\infty]$, which is nonzero because $\tilde C_{\bar\F_q}$ is
a smooth projective curve of genus $g\ge1$ and $(0,0)\ne\infty$.
\end{proof}

\begin{lemma}\label{lem:weil}
Let $\tilde C/\F_q$ be a smooth projective geometrically integral curve of genus $g$, $p\mid q-1$ a
prime, and $h\in\F_q(\tilde C)^\times$ with $\divv h\in p\operatorname{Div}(\tilde C)$ such that the
class of $\frac1p\divv h$ in $\Pic^0(\tilde C_{\bar\F_q})$ is nonzero. Let
$S\subset\tilde C(\F_q)$ contain the $\F_q$-points of $\supp\divv h$. If
\begin{equation}\label{eq:weilbound}
(p-1)(q+1)>(4pg-2p+2)\sqrt q+p\,\#S,
\end{equation}
then there is $P\in\tilde C(\F_q)\smallsetminus S$ with $h(P)\notin\F_q^{\times p}$.
\end{lemma}

\begin{proof}
Let $M=\bar\F_q(\tilde C)$. Then $h$ is not a $p$-th power in $M$ (if $h=ck^p$ then
$\frac1p\divv h=\divv k$), so $z^p-h$ is irreducible over $M$: a factor of degree $0<e<p$ would give
$\eta^e\in M$ for a root $\eta$, hence $\eta\in M$ as $\gcd(e,p)=1$ and $\mu_p\subset M$. Let
$\tilde C'$ be the smooth projective model of $\F_q(\tilde C)(z)$, $z^p=h$. It is geometrically
integral, and $\tilde C'\to\tilde C$ is finite separable of degree $p$. Locally $h=t^{pk}u$ with a
unit $u$, and $(z/t^k)^p=u$ is \'etale as $p\ne\operatorname{char}\F_q$; so the cover is unramified
and $2g'-2=p(2g-2)$ \cite[Tag~0C1F]{Stacks}. If $h(P)\in\F_q^{\times p}$ for all
$P\in\tilde C(\F_q)\smallsetminus S$, then all $p$ points above such $P$ are rational (as
$\mu_p\subset\F_q$), so $\#\tilde C'(\F_q)\ge p(\#\tilde C(\F_q)-\#S)$. The Weil bound
$|\#X(\F_q)-q-1|\le2g_X\sqrt q$ \cite[Thm.~III.11.1]{MilneAV2008} for $X=\tilde C,\tilde C'$ gives
$q+1+2g'\sqrt q\ge p(q+1-2g\sqrt q-\#S)$, i.e.\
$(p-1)(q+1)\le(4pg-2p+2)\sqrt q+p\,\#S$, contradicting \eqref{eq:weilbound}.
\end{proof}

\begin{lemma}\label{lem:threshold}
If $q$ is a prime power with $\sqrt q\ge(1+\sqrt2)p-1$ (in particular if $q\ge6p^2$), then \eqref{eq:weilbound}
holds with $\#S$ replaced by $1+p+2(p-1)g$.
\end{lemma}

\begin{proof}
We have $4pg-2p+2=2(p-1)^2$ and $p(1+p+2(p-1)g)=(p-1)p^2+2p$. Dividing by $p-1$, the claim is
$(\sqrt q-(p-1))^2>2p^2-2p+2p/(p-1)$. By assumption $\sqrt q-(p-1)\ge\sqrt2\,p$, so the left side
is at least $2p^2$, and $2p>2p/(p-1)$. Finally $\sqrt6>1+\sqrt2$.
\end{proof}

\section{Proof of Theorem A}\label{sec:proofA}

Let $\mathcal E\subset\Q$ be the set of rational numbers $x$ such that some point $(x,y)$ lies in the
support of $\sigma_bD_0$ or of $\iota^*\sigma_bD_0$ for some $b$. Since the supports of the $\sigma_bD_0$
have at most $(p-1)g$ geometric points together and $\iota$ preserves $x$, we have
$\#\mathcal E\le(p-1)g$.

For a prime $q\equiv1\pmod p$ let $\mathfrak q_0$, $O$, $\pi$, $\tilde C$ be as in
Lemma~\ref{lem:specialization}. Normalize $f_a=\pi^{-m_a}f^{\sigma_a}$ so that its divisor on
$\mathcal C_O$ is horizontal, let $\tilde f_a$ be its restriction to $\tilde C$, and put
\[
  \tilde\gamma=\prod_{a=1}^{p-1}(\tilde f_a/\tilde f_a\circ\iota)^a\in\F_q(\tilde C)^\times.
\]
Let $S_q\subset\tilde C(\F_q)$ consist of $\infty$, the points with $2y+1=0$ (at most $p$), and,
for each $a$ and each point $R$ in the support of $\sigma_aD_0$, the $\F_q$-points of
$\bar R\cap\tilde C$ and their images under $\iota$. (We take the reductions of all points before
cancellation, not only the support of $\spe\sigma_a\Delta$.)

\begin{proposition}\label{prop:anyq}
Let $p\ge7$, let $q\equiv1\pmod p$ be a prime, and let $P=(x_0,y_0)\in\tilde C(\F_q)\smallsetminus S_q$
with $\tilde\gamma(P)\notin\F_q^{\times p}$, where $x_0\in\Z$. Let $x\in\Q$ be integral at $q$ with
$x\equiv x_0\pmod q$ and $x\notin\mathcal E$, such that $D=1+4x^p$ is positive, not a square in $\Q$,
and has numerator and denominator prime to $p$. Then, $F=\Q(\sqrt D)$ is a real quadratic field with
$p\mid\#K_2(\cO_F)$.
\end{proposition}

\begin{proof}
\emph{Step 1.} Since $D>0$ is not a square, $F=\Q(\sqrt D)$ is real quadratic. Write $D=u/v$ with
$u,v$ prime to $p$; the discriminant $d_F$ divides $4uv$, so $p\nmid d_F$. As $x$ is $q$-integral,
$D\equiv1+4x_0^p\equiv(2y_0+1)^2\not\equiv0\pmod q$ ($2y_0+1\ne0$ since $P\notin S_q$), so $D$ is a
$q$-unit with the same square class as $d_F$ at $q$, and $q$ splits in $F$. Choose
$\mathfrak q\mid q$ in $F$ with $\sqrt D\equiv2y_0+1\pmod{\mathfrak q}$. Then
$Q=(x,(-1+\sqrt D)/2)\in C(F)$ reduces to $P$ modulo $\mathfrak q$ and $\tau Q=\iota Q$.

\emph{Step 2.} As $F\cap K=\Q$ and $q$ splits completely in $F$ and $K$, there is a prime $\mathfrak Q$ of $E$
with $\mathfrak Q\cap F=\mathfrak q$ and $\mathfrak Q\cap K=\mathfrak q_0$ (the primes of $E$ above
$\mathfrak q$ map $\Gal(E/F)\cong\Gal(K/\Q)$-equivariantly onto the primes of $K$ above $q$, on which
the action is transitive); its residue field is $\F_q$, and $\pi$ is still a uniformizer at
$\mathfrak Q$. Since $P,\iota P\notin S_q$, the divisors of $f_a$ and $f_a\circ\iota$ on the regular
scheme $\mathcal C_O$ do not pass through $P$, so these functions are units in the local ring at $P$;
as $Q$ extends to a section of $\mathcal C_{\cO_{E,\mathfrak Q}}$ through $P$, the values $f_a(Q)$,
$f_a(\iota Q)$ are $\mathfrak Q$-units reducing to $\tilde f_a(P)$, $\tilde f_a(\iota P)$. The
normalizing constants cancel in the ratios, so $\gamma_Q\equiv\tilde\gamma(P)\pmod{\mathfrak Q}$, which
is not a $p$-th power in $\F_q^\times$. Hence $\gamma_Q\notin E^{\times p}$.

\emph{Step 3.} Since $x\notin\mathcal E$ and $Q\ne\infty$, neither $Q$ nor $\iota Q$ lies in the support of any
$\sigma_b\Delta=\sigma_bD_0-g\infty$. Proposition~\ref{prop:criterion} gives $p\mid\#K_2(\cO_F)$.

\end{proof}

\begin{theorem}\label{thm:main}
Let $p\ge7$ be a prime and $q\equiv1\pmod p$ a prime with $\sqrt q\ge(1+\sqrt2)p-1$ (for instance
$q\ge6p^2$). Then, there is $P=(x_0,y_0)$ as in Proposition~\ref{prop:anyq}. Consequently, for
every $x\in\Q$ integral at $q$ with $x\equiv x_0\pmod q$ and $x\notin\mathcal E$, such that
$D=1+4x^p$ is positive, not a square, and has numerator and denominator prime to $p$, we have
$p\mid\#K_2(\cO_{\Q(\sqrt D)})$.
\end{theorem}

\begin{proof}
By Lemmas~\ref{lem:specialization} and~\ref{lem:divisor},
$\divv\tilde\gamma=p\sum_aa\bigl(\spe\sigma_a\Delta-\iota^*\spe\sigma_a\Delta\bigr)$, and the class of
$\frac1p\divv\tilde\gamma$ is $\spe\bigl(\sum_aa\cdot2a^{-1}T'\bigr)=2(p-1)\spe(T')=-2\spe(T')$, which is
nonzero in $\Pic^0(\tilde C_{\bar\F_q})$ because $\spe(T')\ne0$ there, $p\,\spe(T')=0$ and $p$ is
odd. A closed point of degree $e$ has at most $e$ rational points in the special fiber of its
closure, so $\#S_q\le1+p+2(p-1)g$; also $S_q$ is $\iota$-stable and contains the $\F_q$-points of
$\supp\divv\tilde\gamma$ (as $\spe\sigma_a\Delta=\spe\sigma_aD_0-g\infty$). By Lemmas~\ref{lem:weil}
and~\ref{lem:threshold} there is $P\in\tilde C(\F_q)\smallsetminus S_q$ with
$\tilde\gamma(P)\notin\F_q^{\times p}$. The rest is Proposition~\ref{prop:anyq}.
\end{proof}

\begin{corollary}\label{cor:integers}
Let $p\ge7$ and let $q$, $x_0$ be as in Theorem~\ref{thm:main}. For every integer $a\ge1$ with
$a\equiv x_0\pmod q$, $4a\not\equiv-1\pmod p$ and $a\notin\mathcal E$, the
field $F=\Q(\sqrt{1+4a^p})$ satisfies $p\mid\#K_2(\cO_F)$. Infinitely many distinct fields arise.
\end{corollary}

\begin{proof}
Here $D=1+4a^p\equiv1+4a\not\equiv0\pmod p$. Moreover $D$ is not a square: if $1+4a^p=w^2$ with
$w=2k+1$, then $a^p=k(k+1)$ with $k,k+1$ coprime, so both are $p$-th powers, which forces $k\in\{0,-1\}$
and $a=0$. So Theorem~\ref{thm:main} applies. The admissible $a$ form a union of residue classes
modulo $pq$ minus the finite set $\mathcal E$.
For a fixed field $\Q(\sqrt{d})$, the equation $1+4a^p=dw^2$ defines a curve of genus $g\ge3$, which
has finitely many rational points by Faltings' theorem \cite{Faltings1983}. Hence infinitely many
fields arise.
\end{proof}

\begin{proof}[Proof of Theorem A]
For $p\ge7$ this is Corollary~\ref{cor:integers}; primes $q$ as in Theorem~\ref{thm:main} exist by
Dirichlet's theorem on primes in arithmetic progressions (or elementarily, as every prime
factor $\ne p$ of $\Phi_p(n)$ is $\equiv1\pmod p$). For
$p=3$, Lemma~\ref{lem:three}(3) applies to the infinitely many squarefree $d\equiv6\pmod9$. For
$p=5$, see Corollary~\ref{cor:five} below (or \cite[Thms.~2.6, 2.9]{Kimura2006Demonstratio} for $p=3,5$).
For $p=2$: $K_2(\Z)$ is generated by $\{-1,-1\}$ \cite[Ex.~III.5.2.2]{Weibel2013}, and the real
Hilbert symbol satisfies $(-1,-1)_\infty=-1$ \cite[Ex.~III.6.2.1]{Weibel2013}; for real $F$ the
composite $K_2(\Z)\to K_2(\cO_F)\to K_2(\R)\to\{\pm1\}$ sends $\{-1,-1\}$ to $-1$, so $K_2(\cO_F)$
has an element of order $2$ for every real quadratic field.
\end{proof}

\begin{remark}
For $p=7,11,13,17,19$ we computed $T'$, $f$ and the residue classes explicitly; see
\S\ref{subsec:explicit}.
\end{remark}

\section{Counting: proof of Theorem B}\label{sec:counting}

\subsection{Squarefree values of binary forms in a cone}
We need a version of Stewart and Top's lower bound \cite[Thm.~2]{StewartTop1995} for the number of
squarefree parts of values of a binary form in which the arguments are restricted to an open cone.
A version with positive arguments (and without the logarithmic loss, for forms whose irreducible
factors have degree at most $6$) is stated in \cite[Prop.~3.1 and the remark after it]{Byeon2006},
with the remark that the proof of \cite{StewartTop1995} applies. (The degree bound $6$ for
squarefree values goes back to Greaves \cite[Theorem~(i)]{Greaves1992}; in Lemma~\ref{lem:positiveST}
we use the bound $2k+1=5$ of \cite[Thm.~1]{StewartTop1995}, which suffices for our application.)
In another direction, Xiao \cite[Thm.~1.1]{Xiao2017} and Stewart and Xiao
\cite[Thm.~1.1]{StewartXiao2021} used the global determinant method to obtain asymptotic formulas
for the number of pairs $(a,b)$ in a box with $\Phi(a,b)$ $k$-free and for the number of $k$-free
integers represented by $\Phi$, under the condition $k>\min\{7r_0/18,\lceil r_0/2\rceil-2\}$, where
$r_0$ is the largest degree of an irreducible factor of $\Phi$. For $k=2$ this condition means
$r_0\le6$, so these results do not apply to the forms $b(b^p+4a^p)$ with $p\ge7$ used below; for
them we use the following version of \cite[Thm.~2]{StewartTop1995}, which holds in every degree at
the cost of a factor $(\log x)^{-2}$.

\begin{lemma}\label{lem:cone}
Let $\Phi\in\Z[X,Y]$ be a binary form of degree $r\ge3$ which is not divisible by the square of a
nonconstant form over $\Q$ and has an irreducible factor of degree at least $2$. Let
$\Omega\subset\R^2$ be a nonempty open cone (i.e.\ $\mu v\in\Omega$ for $v\in\Omega$,
$\mu>0$) on which $\Phi>0$. Fix integers $A,B$ and $M\ge1$, and put
\[
  S^+(x)=\#\left\{\,t\in\Z\;\middle|\;
    \begin{array}{l}
      0<t\le x,\ t\ \textnormal{squarefree, and}\ \Phi(a,b)=tz^2\ \textnormal{for some}\
      (a,b)\in\Omega\cap\Z^2\\
      \textnormal{with}\ (a,b)\equiv(A,B)\pmod M\ \textnormal{and some}\ z\in\Z\smallsetminus\{0\}
    \end{array}\right\}.
\]
Then, $S^+(x)\gg_{\Phi,M,\Omega}x^{2/r}/(\log x)^2$ for $x$ sufficiently large.
\end{lemma}

\begin{proof}
We follow the proof of \cite[Thm.~2]{StewartTop1995} on pp.~954--956 and use its notation: $u$ is the
size parameter of the construction, $H$ is the maximum of the absolute values of the coefficients
of $\Phi$ \cite[p.~956]{StewartTop1995}, and $C_{29}$,
$C'_{32}$ are positive constants depending only on $\Phi$, $M$ and $\Omega$. Since
$\Phi$ is squarefree, in the factorization used there $l=1$ and $\Phi=F_1$, and $G_1$ can be taken to
be an irreducible factor of degree $\ge2$. The statements (16)--(19) of \cite{StewartTop1995} hold
unchanged: for $\ell\in W_1$ (a set of primes $u/2<\ell\le u$), with $v$ a root of $G_1(X,1)$
modulo $\ell$, the lattice $\Lambda_\ell=\{(r,s)\in\Z^2:r\equiv vs\pmod\ell\}$ has determinant $\ell$,
$F_1\equiv0\pmod\ell$ on it, and it has a basis $b_0,b_1$ with $\max$-norms at most
$L:=C_{29}(u\log u)^{1/2}$. Since $v$ is a simple root of $F_1(X,1)$ modulo $\ell$
($\ell\nmid\operatorname{disc}F_1$), it lifts to $v_1$ modulo $\ell^2$, and
$L_1=\{(r,s):r\equiv v_1s\pmod{\ell^2}\}$ is a sublattice of $\Lambda_\ell$ of index $\ell$. (The
set of points of $\Lambda_\ell$ where $F_1\equiv0\pmod{\ell^2}$ is $L_1\cup\ell\Z^2$, which is not a
lattice; this is why we work with $L_1$.) We only change the construction of the point $(a,b)$
satisfying (20) and (21) of \cite{StewartTop1995}. Since $\ell>u/2$, for $u$ large we may and do
assume that $\ell\nmid M\operatorname{disc}(F_1)$ and that $\ell$ does not divide the leading
coefficient of $G_1(X,1)$.

As $\gcd(M,\ell)=1$, the set $\mathcal K=\{w\in\Lambda_\ell:w\equiv(A,B)\pmod M\}$ is a coset
$w_0+M\Lambda_\ell$. A fundamental parallelogram of $M\Lambda_\ell$ has $\max$-diameter at most
$M(|b_0|+|b_1|)\le2ML$, so every point of $\R^2$ is within distance $2ML$ of $\mathcal K$.

Choose $e\in\Omega$ with $|e|_{\max}=1$ and $\delta>0$ with $U(e,\delta)\subset\Omega$
(balls for the $\max$-norm). Then $U(\mu e,\mu\delta)\subset\Omega$ for $\mu>0$. Let
$\mu=4ML/\delta$ and pick $w\in\mathcal K$ with $|w-\mu e|\le2ML$. The three points $w$,
$w+Mb_0$, $w+Mb_1$ lie in $\mathcal K\cap U(\mu e,4ML)\subset\mathcal K\cap\Omega$.

They do not all lie in $L_1$: otherwise $Mb_0,Mb_1\in L_1$, so $M\Lambda_\ell\subset L_1$; also
$\ell\Lambda_\ell\subset L_1$, since $\ell r-v_1\ell s=\ell(r-v_1s)\equiv0\pmod{\ell^2}$ for
$(r,s)\in\Lambda_\ell$. As $\gcd(M,\ell)=1$, this gives $\Lambda_\ell\subset L_1$, contradicting
$[\Lambda_\ell:L_1]=\ell$.

Hence there is $(a,b)\in(\mathcal K\cap\Omega)\smallsetminus L_1$ with
$\max(|a|,|b|)\le\mu+4ML=4(1/\delta+1)ML\le C'_{32}(u\log u)^{1/2}$. For $u$ large this is
$<u/2<\ell$, and $(a,b)\ne0$ (as $0\notin\Omega$), so $(a,b)\notin\ell\Z^2$ and $\ell\nmid b$.
From $(a,b)\in\Lambda_\ell\smallsetminus L_1$ we get $\operatorname{ord}_\ell F_1(a,b)=1$. Thus
$(a,b)$ satisfies (20) and (21) of \cite{StewartTop1995} (with $C'_{32}$ in place of their
constant), and in addition $(a,b)\in\Omega$, so $\Phi(a,b)>0$.

The rest of the argument of \cite[p.~956]{StewartTop1995} applies verbatim. With
\[
  u=(x/rH)^{2/r}/\bigl((C'_{32})^2\log x\bigr)
\]
we have $0<\Phi(a,b)\le x$; writing $\Phi(a,b)=t_\ell z^2$ with
$t_\ell$ squarefree, $\operatorname{ord}_\ell\Phi(a,b)=1$ gives $\ell\mid t_\ell$; each $t$ equals $t_\ell$
for at most $r$ primes $\ell>u/2$; so $S^+(x)\ge\#W_1/r$, and $\#W_1\gg x^{2/r}/(\log x)^2$ by (22)
of \cite{StewartTop1995}.
\end{proof}

\subsection{The case \texorpdfstring{$p\ge7$}{p>=7}}

\begin{theorem}\label{thm:countp}
  For a prime $p$, let $N_p(X)$ be the number of real quadratic fields $F$ with discriminant
  $d_F\le X$ and $p\mid\#K_2(\cO_F)$. Then, for $p\ge7$, $N_p(X)\gg_pX^{2/(p+1)}/(\log X)^2$.
\end{theorem}

\begin{proof}
  Let $q$, $x_0$, $\mathcal E$ be as in Theorem~\ref{thm:main}. The form
  $\Phi(a,b)=b(b^p+4a^p)$ has degree $r=p+1$; $b^p+4a^p$ is irreducible by Capelli's theorem
  ($-4$ is not a $p$-th power in $\Q$) and coprime to $b$, so $\Phi$ is squarefree. Let
  $\Omega=\{a>0,b>0\}$, $M=pq$, and choose $A\equiv x_0\pmod q$, $A\equiv0\pmod p$,
  $B\equiv1\pmod{pq}$. If $(a,b)\in\Omega$ and $(a,b)\equiv(A,B)\pmod M$, then $x=a/b$ is
  $q$-integral with $x\equiv x_0\pmod q$, $p\nmid b$, and $b^p+4a^p\equiv b+4a\equiv1\pmod p$, so
  $D=1+4x^p=(b^p+4a^p)/b^p>0$ has numerator and denominator prime to $p$. Since
  $\Phi(a,b)=D\,b^{p+1}$ and $p+1$ is even, the squarefree part $t$ of $\Phi(a,b)$ satisfies
  $\Q(\sqrt D)=\Q(\sqrt t)$ and $d_{\Q(\sqrt t)}\le4t$. We must discard the pairs with $x\in\mathcal E$
  (finitely many ratios $a:b$, each giving a single square class, since
  $\Phi(\mu a,\mu b)=\mu^{p+1}\Phi(a,b)$) and those with $D$ a square ($t=1$); this removes
  $O(1)$ values of $t$. All other $t$ counted by $S^+(Y)$ give distinct real quadratic fields
  $\Q(\sqrt t)$ with $p\mid\#K_2$ by Theorem~\ref{thm:main}. So
  $N_p(4Y)\ge S^+(Y)-O(1)\gg Y^{2/(p+1)}/(\log Y)^2$ by Lemma~\ref{lem:cone}.
\end{proof}

\subsection{The case \texorpdfstring{$p=5$}{p=5}}

\begin{proposition}\label{prop:five}
  Let $N_5^+(X)$ be the number of real quadratic fields $L$ with $d_L\le X$ and $5\mid h(L)$, where
  $h(L)=\#\Cl(L)$ is the class number. Then, $N_5(20X)\ge N_5^+(X)$.
\end{proposition}

\begin{proof}
  Let $L=\Q(\sqrt\ell)$ with $\ell>1$ squarefree and $5\mid h(L)$ (so $\ell\ne5$). Let $d$ be the
  squarefree part of $5\ell$ and $F=\Q(\sqrt d)$, a real quadratic field with $\Q(\sqrt{5d})=L$. By
  \cite[Thm.~5.5(iii)]{Browkin1992}, the $5$-rank of $\Cl(L)$ is at most the $5$-rank of $K_2(\cO_F)$,
  so $5\mid\#K_2(\cO_F)$. The map $L\mapsto F$ is injective, and $d_F\le4d\le20\ell\le20d_L$.
\end{proof}

Byeon \cite[Thm.~1.1]{Byeon2006} proved $N_5^+(X)\gg X^{1/2}$ by applying a lower bound for
squarefree values of a binary form to Mestre's family \cite{Mestre1983} of real quadratic fields
with $5\mid h$. The bound he uses \cite[Prop.~3.1]{Byeon2006} is Stewart and Top's
\cite[Thm.~1]{StewartTop1995} with the arguments $a,b$ required to be positive, and it is justified
there by the remark that the same proof applies. For completeness we check this.

\begin{lemma}\label{lem:positiveST}
  Let $\Phi\in\Z[X,Y]$ be a binary form of degree $r\ge3$ with nonzero discriminant whose irreducible
  factors over $\Q$ have degree at most $5$. Fix integers $A,B$ and $M\ge1$, and let $w$ be the
  largest positive integer such that $w^2\mid\Phi(a,b)$ for all $(a,b)\equiv(A,B)\pmod M$. Then,
  \[
    \#\left\{\,t\in\Z\;\middle|\;
      \begin{array}{l}
        |t|\le x,\ t\ \textnormal{squarefree, and}\ \Phi(a,b)=tw^2\ \textnormal{for some}\\
        a,b\in\Z\ \textnormal{with}\ a,b\ge1\ \textnormal{and}\ (a,b)\equiv(A,B)\pmod M
      \end{array}\right\}\gg_{\Phi,M,A,B}x^{2/r}.
  \]
\end{lemma}

\begin{proof}
  This is \cite[Thm.~1]{StewartTop1995} with $k=2$ (the hypothesis there is $m\le2k+1=5$), except for
  the positivity of $a,b$. In the proof of \cite[Thm.~1]{StewartTop1995} (\S6, pp.~951--953) all pairs
  that are counted lie in the box $1\le a\le u$, $1\le b\le u$: the sets $U$ and $T$ there consist of
  such pairs, and the final count is of distinct values $\Phi(a,b)$ with $(a,b)\in T$; the auxiliary
  Lemma~2 there likewise counts pairs with $1\le a,b\le x$ \cite[p.~948]{StewartTop1995}. The only
  step which does not respect positivity is the initial reduction to the case $a_ra_0\ne0$, where
  $a_r=\Phi(1,0)$ and $a_0=\Phi(0,1)$, by a substitution
  \begin{equation*}
    \Phi_{\mathcal M}(X,Y)=\Phi(m_1X+m_2Y,m_3X+m_4Y)\quad
    \text{with}\quad \mathcal M=\begin{pmatrix}m_1&m_2\\m_3&m_4\end{pmatrix}\in \text{SL}_2(\Z),
  \end{equation*}
  the congruence classes being transformed accordingly \cite[p.~951]{StewartTop1995}. We take
  $\mathcal M=\bigl(\begin{smallmatrix}1&1\\c&c+1\end{smallmatrix}\bigr)$ with an integer $c\ge0$ such
  that $\Phi(1,c)\Phi(1,c+1)\ne0$ (all but at most $2r$ values of $c$ qualify). Then
  $\Phi_{\mathcal M}(1,0)=\Phi(1,c)\ne0$ and $\Phi_{\mathcal M}(0,1)=\Phi(1,c+1)\ne0$, the discriminant and
  the degrees of the irreducible factors are unchanged, and $\mathcal M$ maps pairs of positive integers
  to pairs of positive integers. Moreover $\mathcal M$ permutes the congruence classes modulo $M$, so
  the unique class $(A',B')$ with $\mathcal M(A',B')^{\mathsf T}\equiv(A,B)^{\mathsf T}\pmod M$ for
  $\Phi_{\mathcal M}$ corresponds to $(A,B)$ for $\Phi$, with the same set of values and the same $w$.
  (The rest of the argument, including Lemma~2 of \cite{StewartTop1995}, which adapts the argument of
  Greaves \cite{Greaves1992}, is used as it stands.) Applying the proof of
  \cite[Thm.~1]{StewartTop1995} to $\Phi_{\mathcal M}$ and $(A',B')$ gives the claim for $\Phi$.
\end{proof}

\begin{proposition}\label{prop:fivecount}
  $N_5^+(X)\gg X^{1/2}$, and hence $N_5(X)\gg X^{1/2}$.
\end{proposition}

\begin{proof}
  This is Byeon's proof of \cite[Thm.~1.1]{Byeon2006}, with Lemma~\ref{lem:positiveST} in place of
  \cite[Prop.~3.1]{Byeon2006}. Let $D(\xi)=4\xi^3+188\xi^2+21824\xi+24761$. By Mestre's
  theorem \cite[Prop.~II.1.3 with $u=12$, $v=1$]{Mestre1983} (see also \cite[Prop.~2.1]{Byeon2006}),
  whose coefficients $B_2,B_4,B_6$ are given on p.~25 of \cite{Mestre1983}, the class number
  of $\Q(\sqrt{D(\xi)})$ is divisible by $5$ for every $\xi\in\Q$ that is integral at $2$ and
  at $241$, with $\xi\not\equiv54\pmod{241}$ and $D(\xi)$ not a square in $\Q$ (here $u^2+9uv-11v^2=241$ is prime and
  $5u-6v=54$). Let $\Phi(a,b)=b(4a^3+188a^2b+21824ab^2+24761b^3)$, of degree $4$; the cubic factor is
  irreducible over $\Q$ and prime to $b$, so $\Phi$ has nonzero discriminant and irreducible factors
  of degrees $1$ and $3$; its coefficients are positive. For integers $a,b\ge1$ with
  $a\equiv b\equiv1\pmod{2\cdot241}$, $\xi=a/b$ is integral at $2$ and at $241$, and $\xi\equiv1\pmod{241}$, and
  $\Phi(a,b)=b^4D(\xi)>0$, so $\Q(\sqrt{D(\xi)})=\Q(\sqrt t)$ where $\Phi(a,b)=tw^2$ as in
  Lemma~\ref{lem:positiveST}, and $d_{\Q(\sqrt t)}\le4t$. Distinct $t>1$ give distinct fields, and
  $t=1$ is the only value to discard. Lemma~\ref{lem:positiveST} with $M=2\cdot241$, $A=B=1$ gives
  $N_5^+(4Y)\ge S(Y)-1\gg Y^{1/2}$, where $S(Y)$ is the count in the lemma. The second assertion
  follows from Proposition~\ref{prop:five}.
\end{proof}

\begin{remark}
  Without inspecting the proof of \cite[Thm.~1]{StewartTop1995}, Lemma~\ref{lem:cone} applied to
  the same form gives the weaker bound $N_5^+(X)\gg X^{1/2}/(\log X)^2$.
\end{remark}

\begin{corollary}\label{cor:five}
  There are infinitely many real quadratic fields $F$ with $5\mid\#K_2(\cO_F)$.
\end{corollary}

\begin{proof}
  This follows from Proposition~\ref{prop:fivecount}.
\end{proof}

\subsection{The case \texorpdfstring{$p=3$}{p=3}}

\begin{proposition}\label{prop:threedens}
  Order real quadratic fields by discriminant. The lower density of those with $3\mid\#K_2(\cO_F)$
  is at least $1/8$, and the upper density is at most $9/16$.
\end{proposition}

\begin{proof}
  Write $F=\Q(\sqrt d)$ with $d$ squarefree and split into (a) $d\equiv6\pmod9$, (b) $d\equiv3\pmod9$,
  (c) $3\nmid d$. Since $d_F\in\{d,4d\}$ and $4\cdot6\equiv6$, $4\cdot3\equiv3\pmod9$, the
  discriminant $d_F$ lies in the same class as $d$. By the local densities of
  \cite[Prop.~2]{NakagawaHorie1988}, the classes (a), (b), (c) have densities $1/8$, $1/8$, $3/4$ among
  real quadratic fields.

  In (a), $3\mid\#K_2(\cO_F)$ always (Lemma~\ref{lem:three}(3)), so the lower density is at least $1/8$.

  In (c), by Lemma~\ref{lem:three}(1), $3\mid\#K_2(\cO_F)$ if and only if $3\mid h(K)$ for
  $K=\Q(\sqrt{-3d_F})$. The map $F\mapsto K$ is a bijection from the fields in (c) onto the imaginary
  quadratic fields $K\ne\Q(\sqrt{-3})$ in which $3$ ramifies, with $|d_K|=3d_F$. By
  \cite[Thm.~1]{NakagawaHorie1988}, applied to the fields with $d_K\equiv r\pmod N$ for
  $(r,N)=(3,9),(6,9)$ (these satisfy their condition $(**)$: an odd prime dividing $r$ and $N$ has its
  square dividing $N$ but not $r$), the average of $\#\Cl(K)[3]$ over these $K$ is $2$, so
  $\sum_{|d_K|\le3X}(\#\Cl(K)[3]-1)\sim N_c(X)$, where $N_c(X)$ is the number of fields in (c) with
  $d_F\le X$. If $3\mid h(K)$ then $\#\Cl(K)[3]-1\ge2$; hence the upper density of
  $3\mid\#K_2(\cO_F)$ within (c) is at most $1/2$.

  In (b), write $d=3m$ with $m\equiv1\pmod3$. By Lemma~\ref{lem:three}(2),
  $3\mid\#K_2(\cO_F)$ if and only if $3\mid h(K')$ for $K'=\Q(\sqrt{-m})$, in which $3$ is inert. The
  map $F\mapsto K'$ is a bijection onto the imaginary quadratic fields in which $3$ is inert, with
  $|d_{K'}|=d_F/3$ (if $m\equiv3\bmod4$ then $d_F=3m$, $d_{K'}=-m$; otherwise $d_F=12m$,
  $d_{K'}=-4m$). The same argument with $d_{K'}\equiv2\pmod3$, i.e.\ $(r,N)=(2,3)$,
  in \cite[Thm.~1]{NakagawaHorie1988} bounds the upper density within (b) by $1/2$.

  Altogether the upper density is at most $1/8+(1/8+3/4)/2=9/16$.
\end{proof}

\begin{proof}[Proof of Theorem B]
  Parts (1), (2), (3) are Theorem~\ref{thm:countp}, Proposition~\ref{prop:fivecount} and
  Proposition~\ref{prop:threedens}.
\end{proof}

\section{Remarks}\label{sec:remarks}

\subsection{Conditional improvements for \texorpdfstring{$p=3$}{p=3}}
In the classes (b) and (c) of the proof of Proposition~\ref{prop:threedens}, which make up $7/8$ of
all real quadratic fields, the question is whether a positive proportion of the corresponding
imaginary quadratic fields (with a local condition at $3$) have class number divisible by $3$. This
is open unconditionally. We record two conditional statements.

\begin{remark}[Pagano's second moment]\label{rem:pagano}
  In a recent preprint \cite[Thm.~1.1]{PaganoPartII}, Pagano announces an absolute constant $C$ with
  $\sum_K(\#\Cl(K)[3])^2\le CX$, the sum over imaginary quadratic fields with $|d_K|\le X$. Assume
  this. For the families $\mathcal K$ in the proof of Proposition~\ref{prop:threedens}, put
  $Y_K=\#\Cl(K)[3]-1\ge0$. Then, summing over $K\in\mathcal K$ with $|d_K|\le X$,
  $\sum Y_K\sim N_{\mathcal K}(X)$ by \cite[Thm.~1]{NakagawaHorie1988}, and
  $\sum Y_K^2\le(B-3+o(1))N_{\mathcal K}$ with $B=\pi^2C/(3\rho)$, where
  $N_{\mathcal K}(X)\sim\rho(3/\pi^2)X$ ($\rho=1/4$ in case (c), $\rho=3/8$ in case (b)). By the
  Cauchy--Schwarz inequality $\#\{K:Y_K>0\}\ge(1+o(1))N_{\mathcal K}/(B-3)$. Hence, with
  $B_c=4\pi^2C/3$ and $B_b=8\pi^2C/9$, the lower density in Proposition~\ref{prop:threedens} would be
  at least
  \[
    \frac18+\frac34\cdot\frac1{B_c-3}+\frac18\cdot\frac1{B_b-3}.
  \]
\end{remark}

\begin{remark}[Pointwise bounds]\label{rem:alpoge}
  In the same argument, the second moment may be replaced by a pointwise bound
  $\#\Cl(K)[3]\le C_\theta|d_K|^\theta$; this gives
  \begin{equation*}
    \#\{F\text{ in (b), resp.\ (c)}:d_F\le X,\ 3\mid\#K_2(\cO_F)\}\gg X^{1-\theta}.
  \end{equation*}
  One may take $\theta=1/3+\varepsilon$ \cite{EllenbergVenkatesh2007} or $\theta=0.3194$
  \cite{ChanKoymans2025}; this gives unconditional lower bounds $\gg X^{2/3-\varepsilon}$ and
  $\gg X^{0.68}$, but no positive density. Alp\"oge has published a list of statements with announced
  machine-checked proofs in Lean \cite{Alpoge2026Statements,SutherlandAlpogeAnonClaude}. One of them
  is the bound $\#\Cl(K)[\ell]\le C(n,\ell,k)\,|d_K|^{1/(k+1)}$ for all number fields $K$ of degree
  $n$ and all $\ell,k\ge1$, with an explicit (fivefold exponential) constant. Assuming it, the count is
  $\gg_\varepsilon X^{1-\varepsilon}$ in each of the classes (b) and (c). No written proof is
  available to us, and we have only checked that the Lean statement expresses the bound above.
\end{remark}

\subsection{Explicit residue classes}\label{subsec:explicit}
For $p=7,11,13,17,19$ we computed $T'$ and $f$ (with $\divv f=p\Delta$
certified by an exact norm computation), and found a prime $q_1$ and a
set $R_p$ of residue classes modulo $q_1$ (Table~\ref{tab:explicit})
such that the following holds: \emph{if $a\ge1$, $a\bmod q_1\in R_p$
  and $4a\not\equiv-1\pmod p$, then
  $p\mid\#K_2(\cO_{\Q(\sqrt{1+4a^p})})$}; here $\mathcal E=\emptyset$.
\begin{table}[ht]
  \centering
  \caption{Explicit families for $p=7,11,13,17,19$: the prime $q_1$, the number $\#R_p$ of residue classes modulo $q_1$, and the first field $\Q(\sqrt{1+4a^p})$ of each family.}\label{tab:explicit}
  \begin{tabular}{rrrl}
    \toprule
    $p$ & $q_1$ & $\#R_p$ & first field $\Q(\sqrt{1+4a^p})$ \\
    \midrule
    7 & 29 & 10 & $a=3$: $\Q(\sqrt{8749})$ \\
    11 & 67 & 33 & $a=2$: $\Q(\sqrt{8193})$ \\
    13 & 53 & 16 & $a=5$: $\Q(\sqrt{4882812501})$ \\
    17 & 103 & 53 & $a=2$: $\Q(\sqrt{524289})$ \\
    19 & 191 & 66 & $a=5$: $\Q(\sqrt{76293945312501})$ \\
    \bottomrule
  \end{tabular}
\end{table}
The sets $R_p$ are:
{\small
  \begin{itemize}[leftmargin=2em]
  \item $p=7$: $3$, $7$, $11$, $14$, $16$, $17$, $21$, $23$, $24$, $25$;
  \item $p=11$: $2$, $4$, $5$, $8$, $11$, $12$, $18$, $26$, $28$, $29$, $30$, $31$, $32$, $33$, $35$, $36$, $38$, $42$, $44$, $45$, $46$, $47$, $48$, $50$, $51$, $52$, $53$, $55$, $56$, $58$, $60$, $63$, $66$;
  \item $p=13$: $5$, $8$, $12$, $14$, $18$, $20$, $22$, $26$, $31$, $33$, $34$, $39$, $45$, $48$, $50$, $51$;
  \item $p=17$: $2$, $4$, $10$, $11$, $12$, $15$, $17$, $19$, $21$, $22$, $24$, $27$, $28$, $29$, $31$, $36$, $37$, $38$, $39$, $40$, $41$, $42$, $45$, $47$, $49$, $51$, $52$, $53$, $55$, $56$, $58$, $59$, $60$, $63$, $65$, $67$, $68$, $69$, $70$, $71$, $73$, $80$, $82$, $86$, $88$, $89$, $92$, $94$, $95$, $96$, $97$, $98$, $99$;
  \item $p=19$: $5$, $6$, $7$, $17$, $19$, $20$, $24$, $25$, $30$, $32$, $33$, $35$, $36$, $42$, $46$, $52$, $57$, $58$, $61$, $67$, $83$, $85$, $88$, $93$, $94$, $95$, $99$, $100$, $101$, $102$, $105$, $107$, $111$, $112$, $113$, $114$, $116$, $118$, $120$, $121$, $123$, $125$, $126$, $128$, $135$, $136$, $137$, $142$, $143$, $144$, $146$, $147$, $150$, $151$, $153$, $154$, $157$, $160$, $162$, $173$, $176$, $177$, $178$, $180$, $182$, $188$.
  \end{itemize}}
These statements follow from the proof of Proposition~\ref{prop:anyq} with $q=q_1$, applied for
each class $r\in R_p$ to a point $P=(r,y_0)\in\tilde C(\F_{q_1})$, where Step 2 is replaced by the
direct verification (iv) below. Lemma~\ref{lem:weil} is not used, so $q_1$ may be smaller than the bound of
Lemma~\ref{lem:threshold}.

\emph{The certificates.} We work with the model $Y^2=H(X)=X^p+4^{p-1}$ of $C$, where $X=4x$ and
$Y=2^{p-1}(2y+1)$; this change of coordinates is invertible over $\Z[1/2]$, and $q_1$ is odd. For
each $p$ the certificate consists of the Mumford representation $(u,v)$ of $T'$ (that is, $u,v\in K[X]$
with $u$ monic of degree at most $g$, $\deg v<\deg u$ and $u\mid v^2-H$, describing the class of
$D_0-g\infty$ as below), polynomials
$A,B\in K[X]$ and a constant $c\in K^\times$, together with $q_1$ and $R_p$. These data were
found by computations modulo many primes, Chinese remaindering and a search over small primes $q$;
how they were found plays no role. The proof uses only the following checks, which are done in
exact arithmetic over $\Q$, $K$ and $\F_{q_1}$.
\begin{enumerate}[label=(\roman*)]
\item The pair $(u,v)$ is a valid Mumford representation with $\deg u=g$; by Cantor's algorithm
  over $K$, $\lambda T'=P_0$ and $\sigma_aT'=a^{-1}T'$ for $1\le a\le p-1$. The argument below
  needs only (ii)--(v); this check confirms that $f$ is a function as in Lemma~\ref{lem:divisor}.
\item $A^2-B^2H=c\,u^p$, of degree $pg$, and $\operatorname{Res}(u,A-Bv)\ne0$. Let $D_0$ be the
  effective divisor of degree $g$ given by $(u,v)$, and $f=A+BY$. The zeros of $f$ in the affine
  part lie over the roots of $u$. By the resultant condition $A-BY$ does not vanish on
  $\supp D_0$, so $f$ does not vanish on $\supp\iota^*D_0$; in particular no point of $D_0$ is fixed
  by $\iota$. Hence the norm identity gives $\divv f=p(D_0-g\infty)$.
\item $q_1$ is a prime with $q_1\equiv1\pmod p$, and the coefficients of $A$ and $B$ are integral
  at $q_1$.
\item Fix a primitive $p$-th root of unity $z_0\in\F_{q_1}$; it determines the prime
  $\mathfrak q_0=(q_1,\zeta_p-\tilde z_0)$ of $K$, where $\tilde z_0\in\Z$ lifts $z_0$. For each $r\in R_p$, with $X_0=4r$:
  $H(X_0)$ is a nonzero square modulo $q_1$, say $H(X_0)\equiv Y_0^2$; for $k=1,\dots,p-1$ the
  reductions of $f^{\sigma_k}$ (that is, $\zeta_p\mapsto z_0^k$) at $(X_0,\pm Y_0)$ are nonzero; and
  $\tilde\gamma(P)=\prod_k\bigl(f^{\sigma_k}(X_0,Y_0)/f^{\sigma_k}(X_0,-Y_0)\bigr)^k$ satisfies
  $\tilde\gamma(P)^{(q_1-1)/p}\ne1$. Let $Q=(a,(-1+\sqrt D)/2)$ and $\mathfrak Q$ be as in the proof of Proposition~\ref{prop:anyq},
  with $x=a$. Since $Q$ has coordinates integral at $\mathfrak Q$ and $f$ is a
  polynomial in $X$ and $Y$, the values $f^{\sigma_k}(Q)$ and $f^{\sigma_k}(\iota Q)$ are
  $\mathfrak Q$-units with these reductions, so $\gamma_Q\equiv\tilde\gamma(P)\pmod{\mathfrak Q}$ is not
  a $p$-th power. (The point $\iota P$ gives $\tilde\gamma(P)^{-1}$, so the choice of $Y_0$ does not
  matter.)
\item The norm $N_{K/\Q}(u)\in\Q[X]$ has no rational root. The supports of the $\sigma_bD_0$ lie
  over the roots of the $\sigma_b(u)$, and $\iota$ preserves $X$, so $\mathcal E=\emptyset$.
\end{enumerate}

For each $p$, the verification script also confirms that no residue class modulo $q_1$ outside
$R_p$ passes the test in (iv). For the first field of each family, Siegel's formula
\cite{Siegel1969} for $\zeta_F(-1)$ confirms $v_p(\zeta_F(-1))\ge1$. The certificates and the
verification script are available in the repository given in the section on code availability
below. With PARI/GP~2.17.4, the verification for all five primes takes less than a minute.

\subsection{Numerical data}\label{subsec:numerical}
By the Birch--Tate formula (proved for odd parts via Mazur--Wiles; see also
\cite[Thm.~77]{Weibel2005}),
$v_p(\#K_2(\cO_F))=v_p(w_2(F))+v_p(\zeta_F(-1))$, where for even $r$ we write $w_r(F)$ for the
largest integer $m$ such that $\Gal(F(\zeta_m)/F)$ has exponent dividing $r$. For the $607925$ real quadratic fields
$\Q(\sqrt d)$ with $d\le10^6$ squarefree we found the proportions with
$p\mid\#K_2(\cO_F)$ in Table~\ref{tab:K2data}, compared with the prediction of \cite[Conj.~1.1]{JKPSZ2020} for $K_{2n}$ with $n=1$, namely
$1-\prod_{i\ge1}(1-p^{-i})$ for $p\ge5$ and $1-\frac78\prod_{i\ge1}(1-3^{-i})$ for $p=3$.
\begin{table}[tb]
\centering
\caption{Real quadratic fields $\Q(\sqrt d)$, $d\le10^6$ squarefree, with $p\mid\#K_2(\cO_F)$: their number, their proportion, and the proportion predicted by \cite[Conj.~1.1, $n=1$]{JKPSZ2020}.}\label{tab:K2data}
\begin{tabular}{rrrr}
\toprule
$p$ & number & proportion & prediction \\
\midrule
3 & 292375 & 0.4809 & 0.5099 \\
5 & 141428 & 0.2326 & 0.2397 \\
7 & 99942 & 0.1644 & 0.1632 \\
\bottomrule
\end{tabular}
\end{table}

For comparison, \cite[p.~17]{Kimura2007RIMSB4} computed, over a large range of fundamental
discriminants $D>0$, the proportion of $D$ with $p\nmid w_4(\Q(\sqrt D))\,\zeta_{\Q(\sqrt D)}(-3)$
for $p=11,13,17,19,23$. The range is stated there as $D<25210001$, but our recomputation below
agrees with those values to within $10^{-4}$ only for a range of size about $10^8$. The values $0.8992$, $0.9173$, $0.9377$, $0.9446$, $0.9546$ found there are
close to $\prod_{i\ge1}(1-p^{-i})=0.9008$, $0.9172$, $0.9377$, $0.9446$, $0.9546$, i.e.\ to the
analogue of the above prediction with $w_4(F)\zeta_F(-3)$ in place of $\#K_2(\cO_F)$.

This agreement is predicted by \cite[Conj.~1.1]{JKPSZ2020}, which covers all $K_{2n}$. For odd
$p$ the $p$-part of $w_4(F)\zeta_F(-3)$ is that of $\#K_6(\cO_F)$ \cite[Thms.~70 and 77]{Weibel2005}
(a consequence of the theorem of Wiles \cite{Wiles1990} and the norm residue theorem of Voevodsky and Rost
\cite{Voevodsky2011,HaesemeyerWeibel2019}), so the relevant
case is $n=3$. For real quadratic $F$, odd $n$ and
$n\not\equiv(p-1)/2\pmod{p-1}$, that conjecture gives probability $\prod_{i\ge1}(1-p^{-i})$ for
$(K_{2n}(\cO_F)/p)^-=0$, where $(\cdot)^\pm$ denotes the $(\pm1)$-eigenspace of the nontrivial
element of $\Gal(F/\Q)$; this is the value predicted by Cohen and Lenstra for the $p$-part of the
class group of an imaginary quadratic field.

For $n=3$ this applies to $p=5$ and to every
$p\ge11$, and the plus part $K_6(\Z)/p$ vanishes for $p\ge5$, since no prime $p\ge5$ divides
$\#K_6(\Z)$ \cite[Rem.~11]{Weibel2005}. In
the terms of \cite[\S\S7--8]{JKPSZ2020}, the reason is that the relevant unit group has rank $u=0$
when $F$ is real and $n$ is odd \cite[Prop.~8.1]{JKPSZ2020}, while for class groups of real
quadratic fields $u=1$; this accounts for the factor $1-1/p$ noticed in
\cite[p.~18]{Kimura2007RIMSB4}. For $p=7$ and $n=3$ the conjecture predicts instead the
probability $\frac{15}{16}\prod_{i\ge1}(1-7^{-i})\approx0.7845$, a case not covered by the data
of \cite{Kimura2007RIMSB4}.

The deviation for $p=7$ comes from a family of fields on which $7$ always divides
$\#K_6(\cO_F)$; the following is a direct consequence of \cite[Thm.~3.1, Prop.~4.4]{JKPSZ2020}.

\begin{proposition}\label{prop:boxB}
Let $D>1$ be a fundamental discriminant with $7\mid D$ such that $-D/7$ is a square modulo $7$,
and let $F=\Q(\sqrt D)$. Then, $7\mid\#K_6(\cO_F)$. These $D$ form a proportion $1/16$ of the
positive fundamental discriminants; in particular, $7\mid\#K_6(\cO_F)$ for a set of real quadratic
fields of lower density at least $1/16$.
\end{proposition}

\begin{proof}
In the notation of \cite[\S3]{JKPSZ2020} take $p=7$, $p^*=-7$, $n=3$ and $d=D$; since $F$ is real,
$F\ne\Q(\sqrt{p^*})$. We have $n\equiv(p-1)/2\pmod{p-1}$, and $p^*D\in\Q_7^{\times2}$ by
\cite[Rem.~4.5]{JKPSZ2020}. Let $E=F(\zeta_7)$, let $\Br(\cO_E[1/7])=H^2_{\mathrm{\acute et}}(\operatorname{Spec}\cO_E[1/7],\mathbb G_m)$
be the cohomological Brauer group and $\Br(\cO_E[1/7])_7$ its $7$-torsion subgroup. By
\cite[Prop.~4.4]{JKPSZ2020}, the component of $\Br(\cO_E[1/7])_7$ on which $\Gal(E/\Q)$ acts
through the character $\omega^{-3}\chi_D$ with $\chi_D$ the quadratic character of $F$ (denoted $\chi_{-3,-1}$ in \cite[\S3]{JKPSZ2020}) is
$\Z/7$, and \cite[Thm.~3.1]{JKPSZ2020} gives $(K_6(\cO_F)/7)^-\ne0$. As
$K_6(\cO_F)\otimes\Z_7\cong H^2_{\mathrm{\acute et}}(\cO_F[1/7];\Z_7(4))$ is finite
\cite[Thm.~70]{Weibel2005}, $7\mid\#K_6(\cO_F)$.

For the density: positive fundamental
discriminants are the squarefree $d>1$ with $d\equiv1\pmod4$ and the $4d$ with $d$ squarefree,
$d\equiv2,3\pmod4$. Since $4$ is a square modulo $7$, in both cases the condition says that $d$ lies
in one of $3$ of the $48$ classes modulo $49$ allowed for squarefree $d$. By M\"obius inversion,
squarefree integers are equidistributed among the classes modulo $4\cdot49$ allowed for them, so
the proportion is $3/48=1/16$.
\end{proof}

We tested this numerically. By \cite[Prop.~4.1]{Cohen1975},
$\zeta_{\Q(\sqrt D)}(-3)=\frac1{120}S(D)$ with
\[
  S(D)=\sum_{\substack{s\in\Z,\ s^2<D\\ s\equiv D\ (\mathrm{mod}\ 2)}}\sigma_3\Bigl(\frac{D-s^2}4\Bigr),\qquad\sigma_3(m)=\sum_{e\mid m}e^3,
\]
and for $p\ge5$ one has $v_p(\#K_6(\cO_F))=v_p(S(D))$: the $p$-part of $w_4(F)$ is $1$ for $p\ge7$ and $5$
for $p=5$, which cancels the factor $5$ of $120$. For the $30396324$ fundamental discriminants
$1<D<10^8$ we found the proportions of fields with $p\nmid\#K_6(\cO_F)$ in Table~\ref{tab:K6data},
compared with \cite[Conj.~1.1, $n=3$]{JKPSZ2020}.

\begin{table}[tbp]
  \centering
  \caption{Proportion of real quadratic fields $\Q(\sqrt D)$, $D$ a fundamental discriminant with $1<D<10^8$, with $p\nmid\#K_6(\cO_F)$, and the proportion predicted by \cite[Conj.~1.1, $n=3$]{JKPSZ2020}.}\label{tab:K6data}
  \begin{tabular}{rrr}
    \toprule
    $p$ & proportion & prediction \\
    \midrule
    5 & 0.7628 & 0.7603 \\
    7 & 0.7856 & 0.7845 \\
    11 & 0.8993 & 0.9008 \\
    13 & 0.9173 & 0.9172 \\
    17 & 0.9377 & 0.9377 \\
    19 & 0.9445 & 0.9446 \\
    23 & 0.9546 & 0.9546 \\
    \bottomrule
  \end{tabular}
\end{table}

For $p=7$, all $1899781$ discriminants of Proposition~\ref{prop:boxB} below $10^8$ have
$7\mid S(D)$, as they must, and on the remaining ones the proportion is $0.8380$, against
$\prod_{i\ge1}(1-7^{-i})\approx0.8368$. The computation (in PARI/GP) obtains all $S(D)\bmod p$ at
once as coefficients of the products of the theta series $\sum_{t\in\Z}T^{t^2}$ and
$\sum_{t\in\Z}T^{t(t+1)}$ with $\sum_{m\ge1}\sigma_3(m)T^m$ in $\F_p[T]$; it was checked against exact values of
$L(-3,\chi_D)$ for $D\le3000$.

\subsection{Positive density for \texorpdfstring{$p\ge5$}{p>=5}}
The data suggest a positive density for every $p$, but for $p\ge5$ our methods give only lower
bounds of the form $X^c$ with $c<1$. For $p=3$, the local condition $d\equiv6\pmod9$ forces divisibility via the term
$S'$ in \eqref{eq:keune}; for $p\ge5$ the ramification index of $E/F$ above $p$ is $p-1$ or
$(p-1)/2$, so $S'=\emptyset$ and no such mechanism exists. A positive density would require
control of the $\chi$-component of $\Cl(F(\zeta_p))$ for the character $\chi=\omega^{-1}\chi_d$ of
order $p-1$, for instance a second-moment bound for it on average over $d$.

\section*{Code availability}
The PARI/GP scripts and their outputs used in \S\ref{subsec:explicit} and \S\ref{subsec:numerical},
including the certificate data of \S\ref{subsec:explicit} and a script that verifies them, are
available at \url{https://github.com/iwaokimura/tame-kernel-real-quadratic} (tag \texttt{arxiv-v1}).

\section*{Use of artificial intelligence tools}
The author used Anthropic's Claude extensively to search the literature, to draft and check
proofs, to write and run the PARI/GP scripts, and to edit the manuscript. The author checked all
of its output, including every proof, every reference and every computation, and takes full
responsibility for the content of this article.

\bibliography{refs}

\newcommand{\etalchar}[1]{$^{#1}$}
\providecommand{\bysame}{\leavevmode\hbox to3em{\hrulefill}\thinspace}
\providecommand{\MR}{\relax\ifhmode\unskip\space\fi MR }
\providecommand{\MRhref}[2]{%
  \href{http://www.ams.org/mathscinet-getitem?mr=#1}{#2}
}
\providecommand{\href}[2]{#2}
\begin{thebibliography}{JKP{\etalchar{+}}20}

\bibitem[Alp26]{Alpoge2026Statements}
Levent Alp{\"o}ge, \emph{Statements ({L}ean files),
  \texttt{statements\_only.tar.gz}},
  \url{https://alpo.ge/statements_only.tar.gz}, 2026, Announced December 7,
  2026.

\bibitem[Bro85]{Browkin1985}
Jerzy Browkin, \emph{On the divisibility by 3 of {$\#K_2\mathfrak{O}_F$} for
  real quadratic fields {$F$}}, Demonstratio Math. \textbf{18} (1985),
  153--159.

\bibitem[Bro92]{Browkin1992}
\bysame, \emph{On the {$p$}-rank of the tame kernel of algebraic number
  fields}, J. Reine Angew. Math. \textbf{432} (1992), 135--149.

\bibitem[Bro00]{Browkin2000}
\bysame, \emph{Tame kernels of quadratic number fields: numerical heuristics},
  Funct. Approx. Comment. Math. \textbf{28} (2000), 35--43.

\bibitem[Bye06]{Byeon2006}
Dongho Byeon, \emph{Real quadratic fields with class number divisible by 5 or
  7}, Manuscripta Math. \textbf{120} (2006), no.~2, 211--215.

\bibitem[CK25]{ChanKoymans2025}
Stephanie Chan and Peter Koymans, \emph{A new pointwise bound for $3$-torsion
  of class groups}, 2025, arXiv:2505.00611.

\bibitem[Coh75]{Cohen1975}
Henri Cohen, \emph{Sums involving the values at negative integers of
  {$L$}-functions of quadratic characters}, Math. Ann. \textbf{217} (1975),
  no.~3, 271--285.

\bibitem[EV07]{EllenbergVenkatesh2007}
Jordan~S. Ellenberg and Akshay Venkatesh, \emph{Reflection principles and
  bounds for class group torsion}, Int. Math. Res. Not. IMRN (2007), Art. ID
  rnm002.

\bibitem[Fal83]{Faltings1983}
Gerd Faltings, \emph{Endlichkeitss{\"a}tze f{\"u}r abelsche {V}ariet{\"a}ten
  {\"u}ber {Z}ahlk{\"o}rpern}, Invent. Math. \textbf{73} (1983), 349--366.

\bibitem[Gar71]{Garland1971}
Howard Garland, \emph{A finiteness theorem for {$K_2$} of a number field}, Ann.
  of Math. (2) \textbf{94} (1971), 534--548.

\bibitem[Gre92]{Greaves1992}
George Greaves, \emph{Power-free values of binary forms}, Quart. J. Math.
  Oxford Ser. (2) \textbf{43} (1992), no.~169, 45--65.

\bibitem[Het89]{Hettling1989}
Karl~F. Hettling, \emph{On odd prime numbers dividing the order of
  {$K_2(\mathfrak o)$}}, Comm. Algebra \textbf{17} (1989), 501--509.

\bibitem[HW19]{HaesemeyerWeibel2019}
Christian Haesemeyer and Charles~A. Weibel, \emph{The norm residue theorem in
  motivic cohomology}, Annals of Mathematics Studies, vol. 200, Princeton
  University Press, Princeton, NJ, 2019.

\bibitem[IR90]{IrelandRosen1990}
Kenneth Ireland and Michael Rosen, \emph{A classical introduction to modern
  number theory}, second ed., Graduate Texts in Mathematics, vol.~84,
  Springer-Verlag, New York, 1990.

\bibitem[JKP{\etalchar{+}}20]{JKPSZ2020}
Bruce~W. Jordan, Zev Klagsbrun, Bjorn Poonen, Christopher Skinner, and Yevgeny
  Zaytman, \emph{Statistics of {$K$}-groups modulo $p$ for the ring of integers
  of a varying quadratic number field}, Tunis. J. Math. \textbf{2} (2020),
  no.~2, 287--307, results cited from arXiv:1703.00108v3.

\bibitem[Keu89]{Keune1989}
Frans Keune, \emph{On the structure of the {$K_2$} of the ring of integers in a
  number field}, $K$-Theory \textbf{2} (1989), no.~5, 625--645.

\bibitem[Kim06]{Kimura2006Demonstratio}
Iwao Kimura, \emph{Divisibility of orders of {$K_2$} groups associated to
  quadratic fields}, Demonstratio Math. \textbf{39} (2006), no.~2, 277--284.

\bibitem[Kim07]{Kimura2007RIMSB4}
\bysame, \emph{Indivisibility of special values of zeta functions associated to
  real quadratic fields}, RIMS K\^oky\^uroku Bessatsu \textbf{B4} (2007),
  7--19.

\bibitem[Mes83]{Mestre1983}
Jean-Fran{\c c}ois Mestre, \emph{Courbes elliptiques et groupes de classes
  d'id{\'e}aux de certains corps quadratiques}, J. Reine Angew. Math.
  \textbf{343} (1983), 23--35.

\bibitem[Mil08]{MilneAV2008}
James~S. Milne, \emph{Abelian varieties}, 2008, Course notes, version 2.00
  (March 16, 2008), \url{https://www.jmilne.org/math/CourseNotes/AV.pdf}.

\bibitem[Mil20]{MilneANT2020}
\bysame, \emph{Algebraic number theory}, 2020, Course notes, version 3.08 (July
  19, 2020), \url{https://www.jmilne.org/math/CourseNotes/ANT.pdf}.

\bibitem[MW84]{MazurWiles1984}
Barry Mazur and Andrew Wiles, \emph{Class fields of abelian extensions of
  {$\mathbb Q$}}, Invent. Math. \textbf{76} (1984), 179--330.

\bibitem[NH88]{NakagawaHorie1988}
Jin Nakagawa and Kuniaki Horie, \emph{Elliptic curves with no rational points},
  Proc. Amer. Math. Soc. \textbf{104} (1988), no.~1, 20--24.

\bibitem[Pag26]{PaganoPartII}
Carlo Pagano, \emph{The second moment of the 3-torsion in class groups of
  quadratic fields is bounded},
  \url{https://github.com/google-deepmind/superhuman/tree/main/cohen_lenstra},
  2026, Preprint dated December 3, 2026, 70 pp.

\bibitem[Sae91]{Saegusa1991}
Satoru Saegusa, \emph{On the divisibility properties of the orders of
  {$K_2O_F$} for certain totally real abelian fields {$F$}}, Tokyo J. Math.
  \textbf{14} (1991), no.~2, 453--457.

\bibitem[Sie69]{Siegel1969}
Carl~Ludwig Siegel, \emph{Berechnung von {Zetafunktionen} an ganzzahligen
  {Stellen}}, Nachr. Akad. Wiss. G\"ottingen, II. Math.-Phys. Kl. (1969),
  87--102.

\bibitem[ST95]{StewartTop1995}
Cameron~L. Stewart and Jaap Top, \emph{On ranks of twists of elliptic curves
  and power-free values of binary forms}, J. Amer. Math. Soc. \textbf{8}
  (1995), no.~4, 943--973.

\bibitem[Sut26]{SutherlandAlpogeAnonClaude}
Andrew~V. Sutherland, \emph{{Alp{\"o}ge--Anonymous--Claude} {L}ean proofs:
  readable edition},
  \url{https://github.com/AndrewVSutherland/alpoge-anon-claude}, 2026, Commit
  d4095ec, December 20, 2026.

\bibitem[SX21]{StewartXiao2021}
Cameron~L. Stewart and Stanley~Yao Xiao, \emph{On the representation of
  {$k$}-free integers by binary forms}, Rev. Mat. Iberoam. \textbf{37} (2021),
  no.~2, 723--748.

\bibitem[Tat71]{Tate1971Symbols}
John Tate, \emph{Symbols in arithmetic}, Actes du Congr{\`e}s International des
  Math{\'e}maticiens (Nice, 1970), Tome 1, Gauthier-Villars, Paris, 1971,
  pp.~201--211.

\bibitem[Tat76]{Tate1976}
\bysame, \emph{Relations between {$K_2$} and {Galois} cohomology}, Invent.
  Math. \textbf{36} (1976), 257--274.

\bibitem[{The}26]{Stacks}
{The Stacks project authors}, \emph{The {S}tacks project}, 2026,
  \url{https://stacks.math.columbia.edu}, accessed December 2026.

\bibitem[Urb86]{Urbanowicz1986}
Jerzy Urbanowicz, \emph{On the divisibility of generalized {B}ernoulli
  numbers}, Applications of algebraic {$K$}-theory to algebraic geometry and
  number theory, Part II (Boulder, 1983), Contemp. Math., vol.~55, Amer. Math.
  Soc., 1986, pp.~711--728.

\bibitem[Voe11]{Voevodsky2011}
Vladimir Voevodsky, \emph{On motivic cohomology with
  {$\mathbb{Z}/l$}-coefficients}, Ann. of Math. (2) \textbf{174} (2011), no.~1,
  401--438.

\bibitem[Wei05]{Weibel2005}
Charles~A. Weibel, \emph{Algebraic {$K$}-theory of rings of integers in local
  and global fields}, Handbook of {$K$}-theory. {Vol.} 1 (Eric~M. Friedlander
  and Daniel~R. Grayson, eds.), Springer, Berlin, 2005, pp.~139--190.

\bibitem[Wei13]{Weibel2013}
\bysame, \emph{The {$K$}-book. {A}n introduction to algebraic {$K$}-theory},
  Graduate Studies in Mathematics, vol. 145, Amer. Math. Soc., 2013.

\bibitem[Wil90]{Wiles1990}
Andrew Wiles, \emph{The {Iwasawa} conjecture for totally real fields}, Ann. of
  Math. (2) \textbf{131} (1990), no.~3, 493--540.

\bibitem[Xia17]{Xiao2017}
Stanley~Yao Xiao, \emph{Power-free values of binary forms and the global
  determinant method}, Int. Math. Res. Not. IMRN (2017), no.~16, 5078--5135.

\end{thebibliography}

\end{document}